\documentclass[11pt,letterpaper,reqno]{amsart}
\usepackage[T1]{fontenc}
\usepackage{lmodern,amsmath,amssymb,amsthm,mathtools,booktabs,geometry}
\usepackage[hidelinks,bookmarksnumbered]{hyperref}
\hypersetup{bookmarksdepth=2,pdftitle={Ellia's Conjecture on Uniform Vector Bundles on Projective Space},
pdfauthor={Rong Du, Yun Gao, Dazhi Zhang},
pdfsubject={Direct proofs of the rank tests and uniformity},
pdfkeywords={uniform vector bundle, projective space, Grassmannian, Chern class, splitting}}
\numberwithin{equation}{section}
\newtheorem{theorem}{Theorem}[section]
\newtheorem{lemma}[theorem]{Lemma}
\newtheorem{proposition}[theorem]{Proposition}

\theoremstyle{definition}
\newtheorem{definition}[theorem]{Definition}
\theoremstyle{remark}
\newtheorem{remark}[theorem]{Remark}
\newcommand{\PP}{\mathbb P}\newcommand{\OO}{\mathcal O}
\newcommand{\Gr}{\operatorname{Gr}}\newcommand{\rk}{\operatorname{rk}}
\newcommand{\FF}{\mathbb F}\newcommand{\QQ}{\mathbb Q}
\newcommand{\ZZ}{\mathbb Z}\newcommand{\Ztwo}{\mathbb Z_2}\newcommand{\Qtwo}{\mathbb Q_2}
\newcommand{\LL}{\mathcal L}
\makeatletter
\renewcommand{\paragraph}{\@startsection{paragraph}{4}{\z@}%
  {1.1ex plus .35ex minus .2ex}{-.65em}{\normalfont\bfseries}}
\@ifundefined{subjclassname@2020}{%
  \@namedef{subjclassname@2020}{\textup{2020} Mathematics Subject Classification}}{}
\makeatother
\title[Ellia's Conjecture on Uniform Vector Bundles]{Ellia's Conjecture on Uniform Vector Bundles\\on Projective Space}
\author[Rong Du]{Rong Du$^{\dag}$}
\address[Rong Du]{School of Mathematical Sciences, Key Laboratory of MEA (Ministry of Education)
and Shanghai Key Laboratory of PMMP\\
East China Normal University\\
Rm. 312, Math. Bldg, No. 500, Dongchuan Road\\
Shanghai, 200241, P. R. China}
\email{rdu@math.ecnu.edu.cn}
\author[Yun Gao]{Yun Gao$^{\ast}$}
\address[Yun Gao]{Department of Mathematics, Shanghai Jiao Tong University\\
Shanghai 200240, P. R. of China}
\email{gaoyunmath@sjtu.edu.cn}
\author[Dazhi Zhang]{Dazhi Zhang}
\address[Dazhi Zhang]{School of Mathematical Sciences, Key Laboratory of MEA (Ministry of Education)
and Shanghai Key Laboratory of PMMP\\
East China Normal University\\
No. 500, Dongchuan Road\\
Shanghai, 200241, P. R. China}
\email{zdz235711@126.com}
\thanks{$^{\dag}$ The first author is sponsored by the National Natural Science Foundation of China
(Grant No. 12471040) and the Science and Technology Commission of Shanghai Municipality
(Grant No. 22DZ2229014).}
\thanks{$^{\ast}$ The second author is sponsored by the National Natural Science Foundation of China
(Grant Nos. 12471042 and 12471078).}
\date{}
\begin{document}
\begin{abstract}
Let \(E\) be a uniform vector bundle on complex projective space of dimension \(n\).
We prove that \(E\) splits if every degree in its restriction to a line occurs
with multiplicity strictly less than \(n-1\).
For the two consecutive degrees \(0,1\), we use the two incidence bundles on
the Grassmannian of lines. We classify the rank conditions modulo two
by a change of polynomial basis. The rank bounds modulo four and a
single Schur coefficient modulo sixteen then force both total Chern
classes to be \(1\) modulo four. A \(2\)-adic argument gives the
vanishing of their positive Chern classes.
For three or more consecutive degrees, the relative second fundamental
form gives a dimension bound through a conormal incidence argument.
After dualizing \(E\) if necessary, we use a secant argument to obtain
a linear subspace in each projective fibre. We then determine the
splitting types of the resulting subbundle and its quotient on every
line by means of the relative second fundamental form. Induction on
the rank reduces the general case to that of two consecutive degrees.
\end{abstract}
\maketitle

\section{Introduction}\label{sec:intro}

By Grothendieck's theorem \cite{grothendieck}, the restriction of a vector
bundle \(E\) on complex projective space \(\PP^n\) to a line \(L\) splits
as a direct sum of line bundles. Write
\[
 E|_L\simeq\OO_L(e_1)^{m_1}\oplus\cdots\oplus\OO_L(e_k)^{m_k},
 \qquad e_1<\cdots<e_k .
\]
The degrees and their multiplicities are uniquely determined by \(E|_L\).
The bundle is \emph{uniform} if these integers are the same for every
line. Even then, the summands on different lines need not come from
line bundles on \(\PP^n\). The question is what the splitting type alone
can tell us about the existence of a global decomposition.
We work over \(\mathbb C\) throughout. By Serre's GAGA theorem~\cite{serre}, the algebraic
and holomorphic formulations of this splitting problem on \(\PP^n\) are equivalent.

\subsection{Background}\label{subsec:background}
The classical results first address this question by bounding the
total rank \(m_1+\cdots+m_k\). Van de Ven treated rank two
\cite{vdv}, and Sato proved that a uniform bundle of rank less than
\(n\) splits \cite{sato}. In rank \(n\), Elencwajg, Hirschowitz and
Schneider~\cite{ehs} showed that the only additional possibilities
are twists of the tangent or cotangent bundle. For the next ranks, see
Ellia and Ballico on rank \(n+1\) \cite{ballico,ellia}, Ballico and
Ellia on rank five over \(\PP^3\) \cite{be}, and Du and Zhou on
bundles of rank less than eight over \(\PP^4\) \cite{dz}.

Ellia proposed a different bound. If each degree occurs just once,
the bundle splits for \(n\ge3\) \cite[Ch.~IV, Prop.~1.1]{ellia}.
Ellia asked whether the same conclusion holds whenever every
multiplicity is strictly less than \(n-1\)
\cite[Ch.~IV, \S1, p.~29]{ellia}. For \(n=3\), these conditions
coincide. Already on \(\PP^4\), however, the conjecture allows
arbitrarily many distinct degrees, each of multiplicity two.
Thus, even in fixed dimension, the total rank need not be bounded.

The distinction between multiplicity and rank also separates this
question from the homogeneity problem. A bundle is homogeneous if
pullback by every projective automorphism preserves its isomorphism
class. Homogeneous bundles are uniform, but the converse fails
\cite{drezet,elenc}. In particular, Denham, Mir\'o-Roig and Schenck
\cite[Th.~3.3]{denham} construct a non-homogeneous uniform bundle of
rank nine on \(\PP^5\), below the proposed homogeneity threshold
\(2n\). Its line type is \((0^4,1^5)\), so neither multiplicity
satisfies Ellia's bound on \(\PP^5\). See also Du \cite{du9}
for the rank-nine case on \(\PP^5\).

\subsection{Main results}\label{subsec:main-results}
We prove Ellia's conjecture in the following form.
\begin{theorem}[Multiplicity splitting]\label{th:main}
Let \(n\ge3\). If for every line \(L\subset\PP^n\) one has
\[
 E|_L\simeq\bigoplus_{i=1}^k\OO_L(e_i)^{m_i},
 \qquad 1\le m_i\le n-2 \quad(1\le i\le k),
\]
then \(E\simeq\bigoplus_{i=1}^k\OO_{\PP^n}(e_i)^{m_i}\).
\end{theorem}
The strict bound is sharp. The Euler sequence restricted to a line gives
\(T_{\PP^n}(-1)|_L\simeq\OO_L^{n-1}\oplus\OO_L(1)\), whereas on
\(\PP^n\) the same sequence gives \(c_2(T_{\PP^n}(-1))=H^2\), with
\(H=c_1(\OO(1))\).

The main arithmetic difficulty already occurs when the splitting
type has two consecutive degrees. After a twist, these degrees are
\(0\) and \(1\). Such types also arise from spaces of matrices of
constant rank \cite{menegatti,lm}. Indeed, the image of a constant-rank
morphism \(\OO^p\to\OO(1)^q\) is a quotient of a trivial bundle
and a subbundle of \(\OO(1)^q\). On every line, the first condition
bounds each degree from below by zero and the second bounds it from
above by one. The rank and first Chern class then determine both
multiplicities. For a related study of uniformity in terms of
presentations by line bundles, see \cite{marchesi}.

\begin{theorem}[Two consecutive degrees]\label{th:two}
Suppose \(n\ge3\) and \(0\le a,b\le n-2\). If
\(E|_L\simeq\OO_L^a\oplus\OO_L(1)^b\) for every line \(L\), then
\(E\simeq\OO^a\oplus\OO(1)^b\).
\end{theorem}

\subsection{Strategy of the proof}\label{subsec:proof-strategy}
Both arguments start from the incidence variety of points and lines.
On each line, the summands of largest degree span a canonical subbundle.
At a fixed point \(x\), their fibres give a family of subspaces of
\(E_x\) parametrized by the lines through \(x\). Studying how these
subspaces vary is a classical method in the theory of uniform bundles
\cite{ellia,oss}. Related constructions with families of rational
curves occur on Fano manifolds, rational homogeneous spaces and
Grassmannians \cite{dfg,dwz,mos}.

In Section~\ref{sec:inc}, we show that, for the splitting type in
Theorem~\ref{th:two}, the subspaces come from a bundle \(B\) of
rank \(b\) on the Grassmannian of lines, and the quotients come from
a bundle \(A\) of rank \(a\). The Pl\"ucker degree of the family at
\(x\) measures its variation. Proposition~\ref{prop:defect} shows
that this degree vanishes exactly when \(E\) splits. It is determined
by \(c_1(B)\), whereas the rank bounds give vanishing in degrees
above \(n-2\). The problem is to pass from these high degrees to
degree one.

Section~\ref{sec:log} makes this passage by taking logarithms of
total Chern classes. Their Schur coordinates become linear
functionals on the Grothendieck group. Lemma~\ref{lem:row-inclusion}
expresses the low-degree functionals as \(\ZZ_2\)-linear combinations
of the high-degree ones. If the positive Chern classes of both
bundles are divisible by \(2^m\), this relation raises the exponent
to \(2m-1\). At \(m=1\), there is no gain. At \(m=2\), iteration forces
vanishing, which explains why a congruence modulo four suffices.

Sections~\ref{sec:binary}--\ref{sec:sixteen} establish this initial
congruence. Modulo two, the total Chern classes of \(A\) and \(B\)
are determined by a pair of integers. We first classify the pairs
that satisfy both rank conditions. Up to duality, the corresponding
conditions modulo four leave only one family of possible
exceptions to \(c(A)\equiv c(B)\equiv1\pmod4\).
We exclude this family by a calculation modulo sixteen.
All reductions are made in integral Chow coordinates, and the
base field remains \(\mathbb C\).

Section~\ref{sec:secants} reduces Theorem~\ref{th:main} to
Theorem~\ref{th:two} and can be read independently of the arithmetic
argument. A gap of at least two between successive degrees allows
a term of the line filtration to descend to \(\PP^n\). When there
are at least three consecutive degrees, we choose an interior degree
and consider all higher summands together. The multiplicity bound
at the chosen degree gives a dimension estimate for a conormal
incidence. A secant argument then produces, for \(E\) or its dual,
a linear space in each projective fibre. The corresponding
subbundle may include only part of the chosen degree.
Proposition~\ref{prop:uniform-envelope} determines precisely how
that degree is divided between the subbundle and the quotient.
Both are uniform, so induction on rank applies.

\section{The incidence sequence and a geometric splitting criterion}\label{sec:inc}
Let \(G=\Gr(2,n+1)\) and let \(U\subset\OO_G^{n+1}\) be its tautological
rank-two subbundle. We write \(\PP(W)\) for the space of one-dimensional
subspaces of \(W\).

\subsection{The incidence factors and the splitting criterion}\label{subsec:incidence-factors}
Consider the incidence variety
\[
 I=\{(x,L):x\in L\}\simeq\PP_G(U),\qquad
 \pi:I\to\PP^n,\qquad \rho:I\to G.
\]
Thus \(\rho^{-1}(L)=L\), whereas \(X_x=\pi^{-1}(x)\simeq\PP^{n-1}\)
is the space of lines through \(x\). On \(I\), put \(h=\pi^*H\);
it is the relative hyperplane class for \(\rho\).

\begin{lemma}\label{incidencelemma}
Under the hypotheses of Theorem~\ref{th:two}, there are vector bundles
\(A\) and \(B\) on \(G\) of ranks \(a\) and \(b\), respectively,
and a natural short exact sequence on \(I\)
\begin{equation}\label{incidence}
 0\longrightarrow\pi^*\OO(1)\otimes\rho^*B
 \longrightarrow\pi^*E\longrightarrow\rho^*A\longrightarrow0.
\end{equation}
On each fibre \(\rho^{-1}(L)=L\), the induced subbundle of \(E|_L\)
is the sum of the degree-one summands in any splitting of \(E|_L\).
\end{lemma}
\begin{proof}
For every \(L\in G\), we have
\(E|_L(-1)\simeq\OO_L(-1)^a\oplus\OO_L^b\). Hence
\[
 \dim_{\mathbb C} H^0(L,E|_L(-1))=b,\qquad H^1(L,E|_L(-1))=0.
\]
By cohomology and base change \cite[Ch.~III, \S12]{hartshorne},
\(B=\rho_*\pi^*(E(-1))\) is locally free of rank \(b\), with
fibre \(B_L\simeq H^0(L,E|_L(-1))\) at \(L\).
Since \(H^0(L,\OO_L(-1))=0\), the evaluation map
\(\rho^*B\to\pi^*(E(-1))\), tensored with \(\pi^*\OO(1)\),
restricts on each fibre to
\[
 \OO_L(1)^b\longrightarrow\OO_L^a\oplus\OO_L(1)^b,
 \qquad s\longmapsto(0,s).
\]
Since this morphism has constant rank \(b\) on \(I\), it identifies
\(\pi^*\OO(1)\otimes\rho^*B\) locally with a direct summand of \(\pi^*E\).
Its cokernel \(\mathcal Q\) is therefore locally free of rank \(a\).
Since \(\mathcal Q|_{\rho^{-1}(L)}\simeq\OO_L^a\) for every \(L\),
base change again gives a vector bundle \(A=\rho_*\mathcal Q\) of rank \(a\).
The evaluation map \(\rho^*A\to\mathcal Q\) is an isomorphism on
each fibre of \(\rho\) and hence on \(I\).
\end{proof}

We call \eqref{incidence} the \emph{incidence sequence} of \(E\).
The bundles \(B\) and \(A\) on \(G\) are its
\emph{positive incidence factor} and \emph{quotient incidence factor},
respectively.

The split bundle \(\OO^a\oplus\OO(1)^b\) has the same splitting type
as \(E\) and second Chern class \(\binom b2 H^2\). We now use \eqref{incidence}
to relate \(c_2(E)-\binom b2 H^2\) to \(c_1(B)\).

\begin{proposition}\label{prop:defect}
Let \(E\) satisfy the hypotheses of Theorem~\ref{th:two}, and let \(B\) be its
positive incidence factor on \(G\). Write \(c_2(E)=cH^2\)
and set \(k_0=c-\binom b2\). Then \(k_0\ge0\) and
\(c_1(B)=-k_0c_1(U^\vee)\). The bundle \(E\) splits if and only if
\(c_1(B)=0\) (equivalently, \(k_0=0\)).
\end{proposition}
\begin{proof}
To determine \(c_1(B)\), we compare \(c_2(\pi^*E)=c\,h^2\) with the
expression obtained by applying the Whitney formula to \eqref{incidence}.
Write \(\ell=c_1(U^\vee)\) and \(\alpha=c_1(B)\).

We first show that \(c_1(A)=-\alpha\). Since \((\det E)|_L\simeq\OO_L(b)\)
for every line \(L\), we have \(\det E\simeq\OO(b)\) and \(c_1(E)=bH\).
Taking determinants in \eqref{incidence} gives
\[
 \pi^*\det E\simeq
 \pi^*\OO(b)\otimes\rho^*\det B\otimes\rho^*\det A .
\]
Indeed, tensoring a rank-\(b\) bundle by a line bundle multiplies
its determinant by the \(b\)-th tensor power of that line bundle.
Taking first Chern classes and writing \(h=\pi^*H\) now gives
\[
 bh=bh+\rho^*\bigl(c_1(B)+c_1(A)\bigr).
\]
After cancelling \(bh\), note that the projective bundle formula for
\(\rho:\PP_G(U)\to G\) implies that the pullback
\(\rho^*:A^1(G)\to A^1(I)\) is injective. Thus, already on \(G\),
we have \(c_1(A)=-c_1(B)=-\alpha\).

Let \(F=\pi^*\OO(1)\otimes\rho^*B\), the subbundle in \eqref{incidence}.
If \(x_1,\ldots,x_b\) are the Chern roots of \(\rho^*B\), then
the roots of \(F\) are \(h+x_1,\ldots,h+x_b\). Hence
\begin{align*}
 c_1(F)&=\sum_i(h+x_i)=bh+\rho^*\alpha,\\
 c_2(F)&=\sum_{i<j}(h+x_i)(h+x_j)
       =\binom b2 h^2+(b-1)h\rho^*\alpha+\rho^*c_2(B).
\end{align*}
Here each \(x_i\) occurs in \(b-1\) of the terms linear in \(h\).
The degree-two part of the Whitney formula for \eqref{incidence} is
\[
 c_2(\pi^*E)=c_2(F)+c_1(F)c_1(\rho^*A)+c_2(\rho^*A).
\]
Since \(c_2(\pi^*E)=c\,h^2\) and \(c_1(\rho^*A)=-\rho^*\alpha\),
substitution gives
\begin{align*}
 c\,h^2
 &=\binom b2 h^2+(b-1)h\rho^*\alpha+\rho^*c_2(B)
   -(bh+\rho^*\alpha)\rho^*\alpha+\rho^*c_2(A)\\
 &=\binom b2 h^2-h\rho^*\alpha
   +\rho^*\bigl(c_2(A)+c_2(B)-\alpha^2\bigr).
\end{align*}
Indeed, the coefficient of \(h\rho^*\alpha\) is \((b-1)-b=-1\),
and \((\rho^*\alpha)^2=\rho^*(\alpha^2)\).
Subtracting \(\binom b2 h^2\) and using \(k_0=c-\binom b2\) yields
\[
 k_0h^2=-h\rho^*\alpha+\rho^*(c_2(A)+c_2(B)-\alpha^2).
\]
At \((x,L)\in I=\PP_G(U)\), the fibre of \(\pi^*\OO_{\PP^n}(-1)\)
is the one-dimensional subspace of \(U_L\) representing~\(x\).
This gives the tautological exact sequence
\[
 0\longrightarrow\pi^*\OO_{\PP^n}(-1)\longrightarrow\rho^*U
 \longrightarrow Q\longrightarrow 0,
\]
where \(Q\) is a line bundle since \(U\) has rank two.
The tautological line subbundle has first Chern class \(-h\).
Since \(c_1(\rho^*U)=-\rho^*\ell\), we obtain
\(c_1(Q)=h-\rho^*\ell\). By the Whitney formula,
\[
 \rho^*c_2(U)=(-h)(h-\rho^*\ell).
\]
Dualizing negates both Chern roots of \(U\) and preserves their product,
so \(c_2(U)=c_2(U^\vee)\). Rearranging gives
\(h^2=h\rho^*\ell-\rho^*c_2(U^\vee)\).

By the projective bundle formula \cite[Ch.~3]{fulton}, \(1,h\) form a basis of \(A^*(I)\)
over \(A^*(G)\) via \(\rho^*\). In codimension two, this gives
\[
 A^2(I)=\rho^*A^2(G)\oplus h\rho^*A^1(G).
\]
Thus, in the identity for \(k_0h^2\) above, replacing \(h^2\) by
\(h\rho^*\ell-\rho^*c_2(U^\vee)\) gives coefficient \(k_0\ell\)
of \(h\) on the left and \(-\alpha\) on the right. Uniqueness of
the decomposition gives \(k_0\ell=-\alpha\) in \(A^1(G)\), that is,
\(c_1(B)=-k_0c_1(U^\vee)\).

To interpret \(k_0\) geometrically, we now study how the subspace
\(F_{(x,L)}\subset E_x\) varies with the line \(L\) through \(x\).
Fix \(x\in\PP^n\). Since the quotient in \eqref{incidence} is locally free,
restriction to \(X_x\) gives a rank-\(b\) subbundle
\(F|_{X_x}\subset E_x\otimes\OO_{X_x}\). By the universal property
of the Grassmannian, this subbundle defines a morphism
\(\phi_x:X_x\to\Gr(b,E_x)\). Its value at \(L\ni x\) is the image of
\(H^0(L,E|_L(-1))\otimes\OO_L(1)_x\to E_x\), independent of a choice
of decomposition.

Write \(\PP^n=\PP(V)\), and let \(\lambda_x\subset V\) be the
one-dimensional subspace representing \(x\). For a line \(L=\PP(W_L)\),
the condition \(x\in L\) means precisely that \(\lambda_x\subset W_L\).
Thus every fibre \(U_{[L]}=W_L\) over a line through \(x\) contains
the same subspace \(\lambda_x\). The map \(L\mapsto W_L/\lambda_x\)
identifies \(X_x\) with \(\PP(V/\lambda_x)\); its inverse takes a
one-dimensional subspace to its inverse image in \(V\) and then
projectivizes. Under this identification, \(W_L/\lambda_x\) is the
fibre of the tautological line bundle \(\OO_{X_x}(-1)\) at \(L\).
Hence, writing \(j=\rho|_{X_x}\), we have an exact sequence
\[
 0\longrightarrow\lambda_x\otimes\OO_{X_x}\longrightarrow j^*U
 \longrightarrow\OO_{X_x}(-1)\longrightarrow0.
\]
Since \(\lambda_x\otimes\OO_{X_x}\) is a trivial line bundle, we have
\(j^*\ell=-c_1(j^*U)=c_1(\OO_{X_x}(1))\).

Let \(\mathcal S\) be the tautological subbundle on \(\Gr(b,E_x)\).
The Pl\"ucker line bundle \(\OO_{\Gr(b,E_x)}(1)\) is the dual of
\(\det\mathcal S\). By construction, \(\phi_x^*\mathcal S\simeq F|_{X_x}\).
Since \(h=\pi^*H\) restricts to zero on \(X_x\), the formula for
\(c_1(F)\) gives
\(c_1(F|_{X_x})=j^*c_1(B)=-k_0j^*\ell\). Hence
\[
 \phi_x^*\OO_{\Gr(b,E_x)}(1)
 \simeq \bigl(\det(F|_{X_x})\bigr)^\vee
 \simeq \OO_{X_x}(k_0).
\]
The pullbacks of the Pl\"ucker coordinates generate \(\OO_{X_x}(k_0)\),
so \(k_0\ge0\). Since \(j^*\ell\) is the hyperplane class on \(X_x\),
the identity \(c_1(B)=-k_0\ell\) shows that \(c_1(B)=0\) if and only
if \(k_0=0\).

Suppose now that \(k_0=0\). The Pl\"ucker coordinates of \(\phi_x\)
are then constant, since \(H^0(X_x,\OO_{X_x})=\mathbb C\).
By the injectivity of the Pl\"ucker embedding, \(\phi_x\) is constant.
In other words, all lines through \(x\) determine the same
\(b\)-dimensional subspace \(W_x\subset E_x\). Thus, on restricting
\eqref{incidence} to \(X_x\), we obtain
\[
 F|_{X_x}=W_x\otimes\OO_{X_x},\qquad
 (\rho^*A)|_{X_x}\simeq(E_x/W_x)\otimes\OO_{X_x}.
\]
The factor \(\pi^*\OO(1)\) in \(F\) is trivial on \(X_x\), so both
\(\rho^*A\) and \(\rho^*B\) are trivial on every \(\pi\)-fibre.

As in the proof of Lemma~\ref{incidencelemma}, cohomology and base change
give vector bundles \(A_0=\pi_*\rho^*A\) and \(B_0=\pi_*\rho^*B\)
on \(\PP^n\). On each \(X_x\), the evaluation maps
\(\pi^*A_0\to\rho^*A\) and \(\pi^*B_0\to\rho^*B\) are isomorphisms
because a trivial bundle on \(X_x\) is recovered from its global sections.
Hence they are isomorphisms on \(I\).

Now restrict these isomorphisms to \(\rho^{-1}(L)\). On this fibre,
\(\pi\) is an isomorphism onto \(L\), whereas \(\rho\) is constant.
Thus \(A_0|_L\simeq A_L\otimes\OO_L\) and
\(B_0|_L\simeq B_L\otimes\OO_L\). Since \(A_0\) and \(B_0\) are
trivial on every line, they are trivial on \(\PP^n\) by
\cite[Ch.~I, Th.~3.2.1]{oss}.

We now have \(\rho^*A\simeq\OO_I^a\) and \(\rho^*B\simeq\OO_I^b\).
Since \(X_x\simeq\PP^{n-1}\) for every \(x\), cohomology and base change
give \(\pi_*\OO_I\simeq\OO_{\PP^n}\) and \(R^1\pi_*\OO_I=0\).
Applying \(\pi_*\) to \eqref{incidence} and using the projection formula
gives the exact sequence
\[
 0\longrightarrow\OO(1)^b\longrightarrow E
 \longrightarrow\OO^a\longrightarrow0.
\]
The vanishing of \(H^1(\PP^n,\OO(1))\) allows us to lift the standard
basis sections of \(\OO^a\) to global sections of \(E\). These lifts
define a right inverse to the quotient map \(E\to\OO^a\), so
\(E\simeq\OO^a\oplus\OO(1)^b\).

Conversely, if \(E\) splits, the degrees of its summands are determined
by its restriction to a line. Thus \(E\simeq\OO^a\oplus\OO(1)^b\),
and the Whitney formula gives \(c_2(E)=\binom b2H^2\), so \(k_0=0\).
\end{proof}

\subsection{Reduction to equal multiplicities and the two rank tests}\label{sec:two-rank-tests}
By Proposition~\ref{prop:defect}, it suffices to show that \(c_1(B)=0\)
under the hypotheses of Theorem~\ref{th:two}. Before turning to the
rank conditions on \(A\) and \(B\), we first reduce to the case
\(a=b=n-2\) by adjoining suitable line bundles. The following
proposition establishes this reduction for any two distinct degrees.

\begin{proposition}\label{prop:balanced}
Let \(n\ge3\), set \(r=n-2\), and fix integers \(d_0<d_1\).
Suppose that every uniform vector bundle on \(\PP^n\) of splitting
type \((d_0^{\,r},d_1^{\,r})\) splits. For \(0\le a,b\le r\), let
\(E\) be a vector bundle on \(\PP^n\) such that
\(E|_L\simeq\OO_L(d_0)^a\oplus\OO_L(d_1)^b\) for every line \(L\).
Then \(E\simeq\OO(d_0)^a\oplus\OO(d_1)^b\).
\end{proposition}
\begin{proof}
Set
\[
 F=E\oplus\OO(d_0)^{\oplus(r-a)}\oplus\OO(d_1)^{\oplus(r-b)}.
\]
The bundle \(F\) is uniform of splitting type \((d_0^{\,r},d_1^{\,r})\).
By hypothesis, \(F\simeq\bigoplus_{j=1}^{2r}\OO(k_j)\) on \(\PP^n\).
Twisting by \(t\) and using additivity of cohomology on finite
direct sums gives
\[
 H^i(\PP^n,F(t))\simeq
 \bigoplus_{j=1}^{2r}H^i(\PP^n,\OO(k_j+t)).
\]
Each summand on the right is zero for every integer \(t\) and
\(0<i<n\).
Since \(E(t)\) is a direct summand of \(F(t)\), its \(i\)-th
cohomology is a direct summand of this zero group. Horrocks'
splitting criterion \cite{horrocks} therefore gives a splitting of \(E\).
Restriction to any line identifies its summands as
\(\OO(d_0)^{\oplus a}\oplus\OO(d_1)^{\oplus b}\).
\end{proof}

With \(d_0=0\) and \(d_1=1\), Proposition~\ref{prop:balanced} reduces
Theorem~\ref{th:two} to the case \(a=b=r=n-2\).
Both incidence factors have rank \(r\), so \(c_j(B)=c_j(A)=0\)
in \(A^j(G)\) for every \(j>r\). To test \(A\), consider the
\emph{normalized dual} \(E^\vee(1)\). Dualizing \eqref{incidence} and
tensoring by \(\pi^*\OO(1)\) shows that its positive incidence factor
is \(A^\vee\), with \(c_j(A^\vee)=(-1)^jc_j(A)\).

Write \(u,v\) for the formal Chern roots of \(U^\vee\) and
\(h_d(u,v)=\sum_{t=0}^d u^{d-t}v^t\). For integers \(i\ge j\ge0\),
define the two-variable Schur polynomial of shape \((i,j)\) by
\[
 s_{i,j}(u,v):=(uv)^j h_{i-j}(u,v)
               =\sum_{t=0}^{i-j}u^{i-t}v^{j+t}.
\]
It is symmetric, so it defines a class in \(A^{i+j}(G)\), denoted by
the same symbol; for example, \(s_{1,0}=c_1(U^\vee)\) and
\(s_{1,1}=c_2(U^\vee)\). The integral Chow ring of \(G\) has relations
\(h_n=h_{n+1}=0\). We call a Schur shape \((i,j)\) \emph{legal} if it fits
inside the \(2\times(n-1)\) rectangle, that is, if \(0\le j\le i\le n-1\).
The corresponding Schur classes form a \(\ZZ\)-basis \cite[Ch.~14]{fulton}.

Let \(\gamma\in A^*(G)\) and let \(F(u,v)\) be any symmetric polynomial
representing \(\gamma\). For each legal shape \((i,j)\), the coefficient
of \(s_{i,j}\) in the Schur expansion of \(\gamma\) is the coefficient
of \(u^{i+1}v^j\) in \((u-v)F(u,v)\).
Indeed, \((u-v)s_{i,j}=u^{i+1}v^j-u^jv^{i+1}\), and no other
Schur polynomial contributes this monomial. Shapes outside the
rectangle vanish in the Chow ring. Truncating polynomials in \(u,v\) at
\(u^{n+1}=v^{n+1}=0\) therefore retains every required coefficient.
The truncated polynomial ring is not the Chow ring.

\section{From a congruence modulo four to splitting}\label{sec:log}
A high Chern class vanishes by
rank, but a low one need not. The logarithm changes products of total
Chern classes into sums. We show that each low-degree coordinate of
this logarithm is a \(2\)-adically integral combination of high-degree
coordinates. Write \(\ZZ_2,\QQ_2\) for the \(2\)-adic integers and
numbers, respectively.

\subsection{The incidence map and logarithmic Chern coordinates}\label{subsec:incidence-map}
To define the logarithm, put \(d=\dim G=2(n-1)\) and let
\(J=\bigoplus_{i\ge1}A^i(G)\) be the ideal of positive-codimension
classes. Products add codimensions, and \(A^i(G)=0\) for \(i>d\);
thus \(J^{d+1}=0\). For a bundle \(W\) on \(G\), the degree-zero
part of \(c(W)\) is \(1\), so \(D=c(W)-1\) lies in \(J\) and
\(D^{d+1}=0\). Its logarithmic Chern coordinates are the Schur
coefficients of the finite sum
\[
 \log c(W)=\sum_{j=1}^{d}\frac{(-1)^{j-1}}{j}D^j
 \quad\text{in } A^*(G)\otimes_{\ZZ}\QQ_2.
\]
No \(2\)-adic convergence is needed because all further terms vanish by
codimension. We work over \(\QQ_2\) to allow the denominators \(j\);
finiteness alone does not make the coordinates \(2\)-adically integral.

To compare these coordinates for the two incidence factors, we first
express both factors in terms of the class of \(E\) in \(K\)-theory.
For a smooth variety \(X\), let \(K^0(X)\) denote the Grothendieck
ring of algebraic vector bundles on \(X\). Its additive group is
generated by their isomorphism classes \([F]\), subject to the
relation \([F]=[F']+[F'']\) for every short exact sequence
\(0\to F'\to F\to F''\to0\), whether or not the sequence splits.
Multiplication is induced by tensor product.
Let \(\pi:I\to\PP^n\) and \(\rho:I\to G\) send an incident pair
\((x,L)\) to \(x\) and \(L\), respectively. The \(K\)-theoretic
pushforward \(\rho_!:K^0(I)\to K^0(G)\) is defined on a vector
bundle \(\mathcal F\) on \(I\) by
\[
 \rho_!([\mathcal F])=[\rho_*\mathcal F]-[R^1\rho_*\mathcal F].
\]
There are no higher terms because \(\rho\) is a projective line bundle.
The direct images are coherent sheaves; their classes in \(K^0(G)\)
are defined by finite locally free resolutions since \(G\) is smooth.
The long exact sequence of direct images makes \(\rho_!\) additive.

\begin{definition}\label{def:incidence-map}
The \emph{incidence map} is the homomorphism of abelian groups
\[
 \Phi=(\Phi_A,\Phi_B)\colon K^0(\PP^n)\longrightarrow K^0(G)\oplus K^0(G)
\]
defined for \(\xi\in K^0(\PP^n)\) by
\[
 \begin{aligned}
 \Phi_B(\xi)&=\rho_!\bigl(\pi^*(\xi\,[\OO(-1)])\bigr),\\
 \Phi_A(\xi)&=\rho_!(\pi^*\xi)-[U^\vee]\,\Phi_B(\xi).
 \end{aligned}
\]
\end{definition}

For \(\xi=[F]\), the product \(\xi\,[\OO(-1)]\) is the class of \(F(-1)\).
If \(E\) has splitting type \((0^a,1^b)\), then \(\Phi_B([E])=[B]\)
by the construction in Lemma~\ref{incidencelemma}. Applying \(\rho_!\)
to \eqref{incidence} gives \(\Phi_A([E])=[A]\), since
\(\rho_!([\pi^*\OO(1)])=[U^\vee]\) and \(\rho_!([\OO_I])=[\OO_G]\).

To compute \(c(B)\) from \([E]\), it suffices to evaluate \(\Phi_B\)
on the line bundle classes \([\OO(j)]\), \(0\le j\le n\). Indeed,
\(K^0(\PP^n)=\ZZ[\tau]/(\tau^{n+1})\), where \(\tau=[\OO(1)]-1\).
By the binomial theorem, \([\OO(j)]=(1+\tau)^j\) is \(\tau^j\) plus an
integer combination of lower powers of \(\tau\). Hence the classes
\([\OO],\ldots,[\OO(n)]\), like \(1,\tau,\ldots,\tau^n\), form a
\(\ZZ\)-basis.
Thus \([E]=\sum_{j=0}^n m_j[\OO(j)]\) for unique integers \(m_j\);
this is an equality of \(K\)-classes, not a splitting of \(E\).
At a point \([\ell]\in\PP(U_L)\), the fibre of \(\OO(1)\) is
\(\ell^\vee\), so a linear form on \(U_L\) defines a section by
restriction to each \(\ell\). For \(j\ge1\), the global sections of
\(\OO(j-1)\) are the homogeneous polynomials of degree \(j-1\) on
\(U_L\), that is, the elements of \(\operatorname{Sym}^{j-1}U_L^\vee\).
Since \(H^1(\PP(U_L),\OO(j-1))=0\), it follows that
\(\Phi_B([\OO(j)])=[\operatorname{Sym}^{j-1}U^\vee]\), with weights
\(iu+(j-1-i)v\), \(0\le i<j\). For \(j=0\), both cohomology groups
of \(\OO(-1)\) vanish, so \(\Phi_B([\OO])=0\).
For negative twists \(j=-s<0\), relative duality likewise gives
\(\Phi_B([\OO(-s)])=-[\operatorname{Sym}^{s-1}U\otimes\det U]\);
the bundle inside the brackets has weights \(-iu-(s+1-i)v\),
\(1\le i\le s\).

By additivity of \(\Phi_B\) and multiplicativity of total Chern classes,
\[
 c(B)=\prod_{j=1}^n c\bigl(\operatorname{Sym}^{j-1}U^\vee\bigr)^{m_j}.
\]
Negative exponents are well defined because each total Chern class
lies in \(1+J\) and \(J\) is nilpotent. Taking the logarithm therefore
expresses each Schur coefficient of \(\log c(B)\) as a linear
combination of the \(m_j\).

The same argument applies to \(A\). We can thus compare different
degrees by viewing these coefficients as linear forms on \(K^0(\PP^n)\).

\begin{definition}\label{def:incidence-rows}
For \(W\in\{A,B\}\) and a legal shape \((i,j)\) of degree \(d=i+j>0\),
let \(R^W_{i,j}\colon K^0(\PP^n)\to\Qtwo\) send \(\xi\) to the
coefficient of \(s_{i,j}\) in \(\log c(\Phi_W(\xi))\).
We identify this functional with its row
\(\bigl(R^W_{i,j}([\OO(k)])\bigr)_{k=0}^n\), which we call an
\emph{incidence row} of degree \(d\).

Put \(r=n-2\). A row is \emph{low} if \(1\le d\le r\) and
\emph{high} if \(r<d\le2n-2\). Let \(\LL_l,\LL_h\subseteq\Qtwo^{n+1}\)
be the \(\Ztwo\)-spans of the low and high rows, respectively, for
both choices of \(W\).
\end{definition}

Each \(R^W_{i,j}\) is additive because the logarithm turns products
of total Chern classes into sums. For \(k=0,1\), the entry vanishes
since \(\Phi_W([\OO(k)])\) is either \(0\) or \([\OO_G]\).

For example, the entry of \(R^B_{1,0}\) indexed by \(k\) is the
coefficient of \(s_{1,0}=u+v\) in \(\log c(\Phi_B([\OO(k)]))\).
For \(k\ge1\), put \(F_k=\operatorname{Sym}^{k-1}U^\vee\), so that
\(\Phi_B([\OO(k)])=[F_k]\). Only \(c_1(F_k)\) contributes in
degree one because every power \((c(F_k)-1)^j\) with \(j\ge2\) has degree
at least two. The first Chern class is the sum of the Chern roots, hence
\[
 c_1(F_k)=\sum_{i=0}^{k-1}\bigl(iu+(k-1-i)v\bigr)
         =\frac{k(k-1)}{2}(u+v).
\]
Indeed, the coefficients of \(u\) run from \(0\) to \(k-1\), and
those of \(v\) run through the same integers in reverse order.
The coefficient of \(s_{1,0}\) is therefore \(\binom{k}{2}\).
For \(k=0\), the entry is zero since \(\Phi_B([\OO])=0\).
Reading the entries in order gives
\(R^B_{1,0}=(\binom{k}{2})_{k=0}^n=(0,0,1,3,\ldots,\binom n2)\).

Our aim is to prove \(\LL_l\subseteq\LL_h\). This expresses each low
row as a \(\Ztwo\)-linear combination of high rows with coefficients
independent of \(\xi\).

Assume \(n\ge4\). The rank bounds kill the Chern classes above
degree \(r\), whereas the splitting criterion in
Proposition~\ref{prop:defect} concerns \(c_1(B)\). To connect these
degrees, we represent the logarithmic rows by polynomials and construct
high-degree rows whose transforms form a basis over \(\Ztwo\).
This lets us transfer divisibility from the high logarithmic coordinates
to the low ones. Starting from a congruence modulo four, we can then
increase the power of two at each step until \(c_1(B)\) vanishes.

\subsection{Polynomial coordinates for the incidence rows}\label{subsec:polynomial-coordinates}

Each incidence row in Definition~\ref{def:incidence-rows} is an
additive map from \(K^0(\PP^n)\) to \(\Qtwo\). It therefore extends
uniquely to a \(\Qtwo\)-linear form on
\(\mathcal K=K^0(\PP^n)\otimes_{\ZZ}\Qtwo\).
We extend the rank and the first Chern class by linearity as well.
Using the line bundle basis from Section~\ref{subsec:incidence-map},
write an arbitrary class \(\xi\in\mathcal K\) as
\(\xi=\sum_{k=0}^n x_k[\OO(k)]\), with \(x_k\in\Qtwo\).
Since \(\OO(k)\) has rank one and first Chern class \(kH\), we have
\[
 \rk\xi=\sum_{k=0}^n x_k,\qquad
 c_1(\xi)=d_\xi H,\qquad d_\xi=\sum_{k=0}^n kx_k.
\]
To keep track of these two invariants, set
\[
 \vartheta\colon\mathcal K\longrightarrow\Qtwo^2,\qquad
 \xi\longmapsto(\rk\xi,d_\xi),\qquad V=\ker\vartheta.
\]
Thus \(V\) consists of those classes \(\xi\in\mathcal K\) for which
both \(\rk\xi\) and \(c_1(\xi)\) vanish. The images of \([\OO]\) and
\([\OO(1)]\) under \(\vartheta\) are \((1,0)\) and \((1,1)\), which
form a basis of \(\Qtwo^2\). Hence these two classes span a complement
to \(V\) in \(\mathcal K\). Explicitly, every \(\xi\in\mathcal K\)
has a unique decomposition
\[
 \xi=\eta+(\rk\xi-d_\xi)[\OO]+d_\xi[\OO(1)],\qquad \eta\in V.
\]

Fix \(W\in\{A,B\}\) and a legal shape \((i,j)\) with \(i+j>0\).
Write the incidence row as
\[
 R=R^W_{i,j}=(r_0,\ldots,r_n),\qquad r_k=R([\OO(k)])\quad(0\le k\le n).
\]
Since \(r_0=r_1=0\), applying \(R\) to the above decomposition gives
\(R(\xi)=R(\eta)\). Thus \(R\) is determined by its restriction to
\(V\).

Conversely, let \(R\in V^\vee\) be any linear form on \(V\).
We extend \(R\) to \(\mathcal K\) by evaluating it only on the
\(V\)-component of each class. Explicitly, we set
\[
 \widetilde R\bigl(\eta+a[\OO]+b[\OO(1)]\bigr)=R(\eta),
 \qquad \eta\in V,\quad a,b\in\Qtwo.
\]
The direct sum decomposition above makes \(\widetilde R\) well defined
and linear. It agrees with \(R\) on \(V\) and vanishes on \([\OO]\)
and \([\OO(1)]\). These conditions determine the value of
\(\widetilde R\) on every class by linearity, so the extension is unique.

For example, since \(\vartheta([\OO(k)])=(1,k)\), subtracting
\((1-k)[\OO]+k[\OO(1)]\) from \([\OO(k)]\) gives its component in
\(V\). Hence
\[
 \widetilde R([\OO(k)])=
 R\bigl([\OO(k)]-(1-k)[\OO]-k[\OO(1)]\bigr).
\]
This formula recovers each entry \(r_k\) of an incidence row from its
restriction to \(V\). We henceforth write \(R\) for both a linear form
on \(V\) and its extension \(\widetilde R\) to \(\mathcal K\).

Since \(\Phi_B([\OO(k)])=[\operatorname{Sym}^{k-1}U^\vee]\) for
\(k\ge1\), we take \(w=k-1\) as the polynomial variable. A polynomial
\(f\in\Qtwo[w]\) represents the row if \(f(k-1)=r_k\) for
\(0\le k\le n\). In particular, \(f(-1)=r_0=0\) and \(f(0)=r_1=0\).
On the space \(P_n=\{f\in\Qtwo[w]_{\le n}: f(-1)=f(0)=0\}\), we
consider the \(\Qtwo\)-linear differential operator
\[
 T\colon P_n\longrightarrow\Qtwo[w]_{\le n-2},\qquad
 f(w)\longmapsto 2\,\frac{d^2 f}{dw^2}(w).
\]

\begin{lemma}\label{lem:row-polynomials}
For each \(R\in V^\vee\), there is a unique \(f_R\in P_n\) such that
\[
 f_R(k-1)=R([\OO(k)])\qquad\text{for every }k\in\ZZ.
\]
The map \(R\mapsto f_R\) identifies \(V^\vee\) with \(P_n\).
Moreover, \(T\) is an isomorphism and commutes with the reflection
\(w\mapsto-1-w\).
\end{lemma}
\begin{proof}
Let \(\tau=[\OO(1)]-1\) as in Section~\ref{subsec:incidence-map}.
Since \(\tau^{n+1}=0\), the binomial expansion
\[
 [\OO(k)]=(1+\tau)^k=\sum_{\nu=0}^n\binom{k}{\nu}\tau^\nu
\]
holds even for negative integers \(k\). Thus
\[
 f_R(w)=\sum_{\nu=0}^n\binom{w+1}{\nu}R(\tau^\nu)
\]
has degree at most \(n\) and takes the required values. In particular,
\(f_R(-1)=f_R(0)=0\). The values at \(-1,0,\ldots,n-1\) determine
\(f_R\) uniquely.

Conversely, for \(f\in P_n\), the assignment \([\OO(k)]\mapsto f(k-1)\)
on the basis \([\OO(k)]\), \(0\le k\le n\), defines a linear form
vanishing on \([\OO]\) and \([\OO(1)]\). Its restriction to \(V\)
gives the inverse of \(R\mapsto f_R\).

Since \(P_n=w(w+1)\Qtwo[w]_{\le n-2}\), both \(P_n\) and
\(\Qtwo[w]_{\le n-2}\) have dimension \(n-1\). If \(f\in P_n\)
satisfies \(Tf=0\), then \(f''=0\), so \(f(w)=aw+b\) for some
\(a,b\in\Qtwo\). Since \(f(-1)=f(0)=0\), we obtain \(a=b=0\).
Thus \(T\) is injective and hence an isomorphism. The chain rule gives
\(T(f(-1-w))=(Tf)(-1-w)\).
\end{proof}

For each incidence row \(R\), we call \(Tf_R=2f_R''\) the
\emph{transform} of \(R\). For example, \(R^B_{1,0}\) is represented
by \(f(w)=w(w+1)/2\), so its transform is the constant polynomial \(2\).
By Lemma~\ref{lem:row-polynomials}, the map \(R\mapsto Tf_R\) is
linear and injective. Hence, for any incidence rows \(R_1,\ldots,R_m\)
and any \(a_1,\ldots,a_m\in\Ztwo\), we have
\[
 \sum_{\nu=1}^{m}a_\nu R_\nu=0
 \quad\Longleftrightarrow\quad
 \sum_{\nu=1}^{m}a_\nu Tf_{R_\nu}=0.
\]
This equivalence does not require \(T^{-1}\) to preserve integrality.

Let \(f^W_{i,j}\) represent \(R^W_{i,j}\). We compute the polynomials
for \(B\) and recover those for \(A\) by reflection.
For \(d\ge1\) and integers \(w\ge0\), put
\begin{equation}\label{F}
 F_d(w;u,v)=\frac1d\sum_{a=0}^{w}\bigl(au+(w-a)v\bigr)^d.
\end{equation}
Expanding \((wv+a(u-v))^d\) gives terms proportional to
\(w^{d-m}a^m\). Since \(\sum_{a=0}^w a^m\) is a polynomial in \(w\)
of degree \(m+1\), \(F_d\) extends to a polynomial of degree at most
\(d+1\) in \(w\). On \(\QQ[u,v,w]\), we let \(T\) act as
\(2\,\partial^2/\partial w^2\). Write \([s_{i,j}]\) for extraction of the coefficient
of \(s_{i,j}\) as in Section~\ref{sec:two-rank-tests}.

\begin{lemma}\label{lem:row-reflection}
For every legal shape \((i,j)\) of degree \(d=i+j>0\), we have
\begin{align}
 f^B_{i,j}(w)&=(-1)^{d-1}[s_{i,j}]F_d(w;u,v),\notag\\
 f^A_{i,j}(w)&=(-1)^d f^B_{i,j}(-1-w).\label{reflection}
\end{align}
\end{lemma}
\begin{proof}
On \(I=\PP_G(U)\), put \(S=\pi^*\OO(-1)\) and \(Q=\rho^*U/S\).
Here \(u=c_1(S^\vee)=h\) and \(v=c_1(Q^\vee)=\rho^*\ell-h\)
realize the formal Chern roots of \(U^\vee\). For \(k\ge1\), the filtration of
\(\rho^*\operatorname{Sym}^{k-1}U^\vee\) induced by \(S\subset\rho^*U\)
has line bundle quotients \((S^\vee)^{\otimes a}\otimes
(Q^\vee)^{\otimes(k-1-a)}\) with first Chern classes
\(x_a=au+(k-1-a)v\), \(0\le a<k\). Expanding \(\sum_a\log(1+x_a)\) gives
\[
 \bigl(\log c(\Phi_B([\OO(k)]))\bigr)_d
 =\frac{(-1)^{d-1}}d\sum_{a=0}^{k-1}x_a^d
 =(-1)^{d-1}F_d(k-1;u,v).
\]
Comparing the coefficients of \(s_{i,j}\) proves the first identity
for every nonnegative integer \(w\). Since both sides are polynomials
in \(w\), they agree identically.

To compute \(\Phi_A\), dualize the tautological sequence
\(0\to S\to\rho^*U\to Q\to0\) and tensor by \(\pi^*\OO(k-1)\).
Since \(Q^\vee\simeq\rho^*(\det U^\vee)\otimes S\), this gives
\[
 0\longrightarrow \rho^*(\det U^\vee)\otimes\pi^*\OO(k-2)
 \longrightarrow \rho^*U^\vee\otimes\pi^*\OO(k-1)
 \longrightarrow \pi^*\OO(k)\longrightarrow0.
\]
Applying \(\rho_!\) and using the projection formula together with
Definition~\ref{def:incidence-map}, we obtain
\[
 \Phi_A([\OO(k)])
 =\rho_!([\pi^*\OO(k)])-[U^\vee]\,\Phi_B([\OO(k)])
 =-[\det U^\vee]\,\Phi_B([\OO(k-1)]).
\]
For \(k\ge2\), the formulas for positive and negative twists in
Section~\ref{subsec:incidence-map} therefore give
\[
 \Phi_A([\OO(k)])
 =-[\operatorname{Sym}^{k-2}U^\vee\otimes\det U^\vee]
 =\bigl(\Phi_B([\OO(1-k)])\bigr)^\vee.
\]
Duality negates each Chern root, so it multiplies the degree-\(d\)
part of the logarithm by \((-1)^d\). By Lemma~\ref{lem:row-polynomials},
\(f^A_{i,j}(k-1)=(-1)^d f^B_{i,j}(-k)\) for every \(k\ge2\).
Since \(-k=-1-w\), this proves \eqref{reflection} at infinitely many
points and hence identically.
\end{proof}

The sign \((-1)^{d-1}\) is constant along each row and is a unit in
\(\Ztwo\), so it does not affect the \(\Ztwo\)-span of the rows.
To prove \(Tf^W_{i,j}\in\Ztwo[w]\), we apply the Euler--Maclaurin
formula to \(dF_d\) in \eqref{F}. The endpoint term
\(w^d(u^d+v^d)/2\) is the average of the first and last
summands. The factor \(2\) in \(T\) cancels the factor \(1/2\) and
replaces \(B_{2s}\) by the \(2\)-adic unit \(2B_{2s}\).

\subsection{The Euler--Maclaurin formula and \texorpdfstring{\(2\)}{2}-adic integrality}

Recall that the Bernoulli numbers \(B_m\) are defined by the formal power series
\[
 \frac{t}{e^t-1}=\sum_{m\ge0}B_m\frac{t^m}{m!}.
\]
Thus \(B_0=1\), \(B_1=-1/2\), and \(B_2=1/6\). Since
\(t/(e^t-1)+t/2\) is even, \(B_{2j+1}=0\) for \(j\ge1\).
We write
\[
 \ZZ_{(2)}=\QQ\cap\ZZ_2 \qquad \text{(inside \(\QQ_2\)).}
\]
\begin{lemma}\label{bernoulli}
For every $s\ge1$, $2B_{2s}$ is a unit in $\ZZ_{(2)}$;
in particular, $2B_{2s}\equiv1\pmod2$.
\end{lemma}
\begin{proof}
Multiplying the defining series by \(e^t-1\) and comparing coefficients
of \(t^{2s+1}\) gives \(\sum_{k=0}^{2s}\binom{2s+1}{k}B_k=0\).
Set \(C_j=2B_{2j}\). Using \(B_0=1\) and \(B_1=-1/2\) gives the recurrence
\[
 (2s+1)C_s=(2s-1)-
             \sum_{j=1}^{s-1}\binom{2s+1}{2j}C_j.
\]
The base case is \(C_1=1/3\equiv1\pmod2\) in \(\ZZ_{(2)}\).
For \(s\ge2\), assume that \(C_j\in\ZZ_{(2)}\) and
\(C_j\equiv1\pmod2\) for \(1\le j<s\). Adding the binomial expansions
of \((1+1)^{2s+1}\) and \((1-1)^{2s+1}\) cancels the odd-indexed
terms and doubles the even-indexed terms. Hence
\[
 \sum_{j=0}^{s}\binom{2s+1}{2j}
 =\frac{(1+1)^{2s+1}+(1-1)^{2s+1}}{2}=2^{2s}.
\]
The terms with \(j=0\) and \(j=s\) in this binomial sum are \(1\)
and \(2s+1\), respectively. By the induction hypothesis,
\(C_j\equiv1\pmod2\) for \(1\le j<s\), so the sum in the recurrence
for \(C_s\) satisfies
\[
 \sum_{j=1}^{s-1}\binom{2s+1}{2j}C_j
 \equiv\sum_{j=1}^{s-1}\binom{2s+1}{2j}
 =2^{2s}-1-(2s+1)\equiv0\pmod2.
\]
Thus the right-hand side of the recurrence lies in \(\ZZ_{(2)}\) and
is congruent to \(2s-1\equiv1\pmod2\). Dividing by the odd integer
\(2s+1\), a unit congruent to \(1\pmod2\), gives \(C_s\in\ZZ_{(2)}\)
and \(C_s\equiv1\pmod2\), completing the induction.
\end{proof}

Recall the Euler--Maclaurin summation formula \cite[\S2.10(i)]{dlmf} for a polynomial \(g\)
of degree \(d\). For any positive integer \(w\),
\[
 \begin{aligned}
 \sum_{i=0}^{w}g(i)
 &=\int_0^w g(x)\,dx+\frac{g(0)+g(w)}2\\
 &\quad+\sum_{\substack{s\ge1\\2s-1\le d}}
 \frac{B_{2s}}{(2s)!}
 \bigl(g^{(2s-1)}(w)-g^{(2s-1)}(0)\bigr).
 \end{aligned}
\]
The sum includes both endpoints. The formula is exact because all
derivatives of order greater than \(d\) vanish.

\begin{lemma}\label{EM}
For every $d\ge1$, the following identity holds over
$\QQ[u,v,w]$.
\begin{align}
 TF_d={}&2h_d(u,v)w^{d-1}
 +(d-1)(u^d+v^d)w^{d-2}\notag\\
 &+\sum_{\substack{s\ge1\\2s\le d-1}}
 (2B_{2s})\binom{d-1}{2s}(u-v)^{2s-1}
 (u^{d+1-2s}-v^{d+1-2s})w^{d-1-2s}.
                                                    \label{EMformula}
\end{align}
For \(d=1\), the second term is omitted. We have \(TF_d\in\Ztwo[u,v,w]\).
For each legal shape \((i,j)\) of degree \(d\) and \(W=A,B\), we have
\[
 Tf^W_{i,j}\in\Ztwo[w]_{\le\min\{d-1,n-2\}}.
\]
\end{lemma}
\begin{proof}
Apply the Euler--Maclaurin summation formula with
\(g(x)=(wv+(u-v)x)^d\). By \eqref{F}, the sum is
\(\sum_{i=0}^{w}g(i)=dF_d(w;u,v)\). Integrating gives
\[
 \int_0^w g(x)\,dx
 =\frac{(wu)^{d+1}-(wv)^{d+1}}{(d+1)(u-v)}
 =\frac{w^{d+1}}{d+1}\,h_d(u,v),
\]
since \(u^{d+1}-v^{d+1}=(u-v)\sum_{j=0}^{d}u^{d-j}v^j
=(u-v)h_d(u,v)\). The last expression is polynomial, so it also
applies when \(u=v\). At the endpoints, \(g(0)=(wv)^d\) and
\(g(w)=(wu)^d\), giving
\[
 \frac{g(0)+g(w)}2=\frac{w^d}{2}(u^d+v^d).
\]
The \((2s-1)\)st derivative difference is
\[
 (2s-1)!\binom d{2s-1}(u-v)^{2s-1}
 (u^{d+1-2s}-v^{d+1-2s})w^{d+1-2s}.
\]
Divide by $d$ as in \eqref{F} and differentiate twice,
then multiply by two. With $m=d+1-2s$, the coefficient
simplifies by the exact identity
\[
 \frac{m(m-1)}{d(2s)}\binom d{2s-1}
                         =\binom{d-1}{2s}.
\]
The possible term with $m=1$ differentiates to zero.
By Lemma~\ref{bernoulli}, each \(2B_{2s}\) is a \(2\)-adic unit,
so \(TF_d\) has coefficients in \(\Ztwo\) and \(w\)-degree at most \(d-1\).

Since \(T\) acts only on \(w\), Lemma~\ref{lem:row-reflection} gives
\(Tf^B_{i,j}=(-1)^{d-1}[s_{i,j}]TF_d\). Extracting this Schur
coefficient amounts to taking the coefficient of \(u^{i+1}v^j\) in
\((u-v)TF_d\), so it preserves integrality and the degree bound.
By \eqref{reflection} and Lemma~\ref{lem:row-polynomials}, the same
holds for \(Tf^A_{i,j}\). Finally, both row polynomials lie in \(P_n\),
so their transforms have degree at most \(n-2\).
\end{proof}

\subsection{Expressing low rows in terms of high rows}\label{subsec:high-row-basis}

By Lemma~\ref{EM}, the transforms of low rows have degree at most
\(n-3\). We shall choose high rows whose transforms form a basis of
\(\Ztwo[w]_{\le n-2}\). To compute their reductions modulo two, put
\(t=i+j\) and \(d=2t\) for \(i,j\ge1\), and write
\[
 \widetilde R^B_{i,j}(w)=[u^{2i}v^{2j+1}]\bigl((u-v)TF_d(w;u,v)\bigr).
\]

\enlargethispage{\baselineskip}
\begin{lemma}\label{binaryrows}
If \(d>n\), \(2i\le n\), and \(2j+1\le n\), then
\(\widetilde R^B_{i,j}(w)\) lies in \(\Ztwo[w]\) and satisfies
\begin{equation}\label{rowmod2}
 \widetilde R^B_{i,j}(w)\equiv
 \binom{i+j-1}{i}\,w(1+w)^{2j-2}\pmod2.
\end{equation}
\end{lemma}
\begin{proof}
For \(a=2i\) and \(b=2j+1\), put \((p_1,p_2)=(\max(a,b)-1,\min(a,b))\).
Since \(a\ne b\) and \(a,b\le n\), this is a legal shape of degree \(d\).
By Lemmas~\ref{lem:row-reflection} and~\ref{EM},
\(\widetilde R^B_{i,j}=\pm Tf^B_{p_1,p_2}\in\Ztwo[w]\).
The sign from ordering the exponents and the logarithmic sign both
disappear modulo two. After multiplication by \(u-v\), each monomial
in the first two terms of \eqref{EMformula} has an exponent at least
\(d>n\), so neither term contributes to \(u^av^b\).
For a Bernoulli term, set $q=t-s\ge1$. Modulo two, its
alternant is
\[
 \binom{2t-1}{2s}(u+v)^{2s}
                    (u^{2q+1}+v^{2q+1})w^{2q-1}.
\]
Since \((u+v)^{2s}\equiv(u^2+v^2)^s\pmod2\), only \(v^{2q+1}\)
can contribute to the prescribed even \(u\)-exponent. The coefficient
of \(u^av^bw^{2q-1}\) is therefore
\[
 \binom{2t-1}{2s}\binom{s}{i}
 \equiv\binom{t-1}{q-1}\binom{t-q}{i}
 =\binom{t-1}{i}\binom{j-1}{q-1}\pmod2.
\]
The congruence follows from the binary binomial rule and \(s=t-q\).
The equality is a factorial identity, with out-of-range coefficients
taken to be zero. Sum over $1\le q\le j$ to obtain
\[
 \binom{t-1}{i}\sum_q\binom{j-1}{q-1}w^{2q-1}
 =\binom{t-1}{i}w(1+w^2)^{j-1}.
\]
This is \eqref{rowmod2} in characteristic two.
\end{proof}

Put $M=\lfloor n/2\rfloor$ and $J=\lfloor(n-1)/2\rfloor$.
Let \(b\) be the number of binary digits of \(M\), and use \(b\) digits
throughout this construction, inserting leading zeros when necessary.
For \(b\)-digit strings \(x,y\), write \(x_t,y_t\in\{0,1\}\) for
their digits at \(2^t\). Define the bitwise AND \(x\mathbin{\&}y\)
to have digit \(x_ty_t\), and the complement \(\mathord{\sim}y\)
to have digit \(1-y_t\), at each position \(0\le t<b\).
For \(1\le j\le J\), put \(m_t=M_t\) and \(e_t=(j-1)_t\), and set
\begin{equation}\label{ichoice}
 i=M\mathbin{\&}\mathord{\sim}(j-1)
   =\sum_{t=0}^{b-1}m_t(1-e_t)2^t .
\end{equation}
Thus \(i\) keeps exactly the \(1\)-digits of \(M\) at which \(j-1\)
has digit \(0\); the remaining \(1\)-digits of \(M\) form
\(M\mathbin{\&}(j-1)\).
Since $j-1<M$, we have $i\ge1$. Also $i\le M$ and
\[
 i+j=M+j-(M\mathbin{\&}(j-1))\ge M+1.
\]
Thus $d=2(i+j)>n$, while $d\le2n-2$ and both alternating
exponents are at most $n$. Moreover, $i$ and $j-1$ have no
common binary bit, so
$\binom{i+j-1}{i}=1\pmod2$.
For the corresponding legal shape \((p_1,p_2)\) in the proof of
Lemma~\ref{binaryrows}, we obtain
\[
 Tf^B_{p_1,p_2}(w)\equiv a_j(w):=w(1+w)^{2j-2}\pmod2.
\]
Since \(T\) commutes with reflection by Lemma~\ref{lem:row-polynomials},
\eqref{reflection} gives
\[
 Tf^A_{p_1,p_2}(w)\equiv a_j(-1-w)\equiv b_j(w):=(1+w)w^{2j-2}\pmod2.
\]
For $j\ge2$, $a_j$ has leading degree $2j-1$ and
$a_j+b_j$ has leading degree $2j-2$, both with coefficient
one. The same is true at $j=1$, when $a_1=w$ and
$a_1+b_1=1$. Therefore these $2J$ reductions form a
triangular basis of $\FF[w]_{\le2J-1}$.

If $n$ is odd, $2J-1=n-2$, and this is already the entire
target. If $n$ is even, it covers degrees through $n-3$.
In this case, take the additional high row \(R^B_{n-1,1}\).
In \eqref{EMformula} with \(d=n\), the coefficient of \(u^nv\) in
\((u-v)TF_n\) receives no contribution from \(h_n\), since
\((u-v)h_n=u^{n+1}-v^{n+1}\). The endpoint term contributes
\(-(n-1)w^{n-2}\), and all Bernoulli terms have lower degree in \(w\).
As \(n-1\) is odd, Lemma~\ref{lem:row-reflection} shows that the
reduction of \(Tf^B_{n-1,1}\) has leading term \(w^{n-2}\).
This completes the basis.

\begin{lemma}\label{lem:row-inclusion}
Let \(n\ge4\). Every incidence row of degree \(1\le d\le n-2\) is a
\(\Ztwo\)-linear combination of incidence rows of degrees
\(n-1\le d'\le2n-2\). Equivalently, in the notation of
Definition~\ref{def:incidence-rows}, \(\LL_l\subseteq\LL_h\).
\end{lemma}
\begin{proof}
Let \(g_1,\ldots,g_{n-1}\in P_n\) be the polynomials representing the
high rows chosen above. In the monomial basis \(1,w,\ldots,w^{n-2}\),
the coefficient matrix of \(Tg_1,\ldots,Tg_{n-1}\) has entries in
\(\Ztwo\) and odd determinant. Its determinant is therefore a unit in
\(\Ztwo\), so the matrix is invertible over \(\Ztwo\). Thus the
\(Tg_k\) form a \(\Ztwo\)-basis of \(\Ztwo[w]_{\le n-2}\).

Let \(f\in P_n\) represent a low row. By Lemma~\ref{EM},
\(Tf\in\Ztwo[w]_{\le n-3}\), so \(Tf=\sum_{k=1}^{n-1}a_k Tg_k\)
for some \(a_k\in\Ztwo\). Lemma~\ref{lem:row-polynomials} gives
\(f=\sum_{k=1}^{n-1}a_k g_k\). Evaluating at \(w=-1,0,\ldots,n-1\)
gives the same relation among the rows.
\end{proof}

\subsection{Iterating the divisibility estimate}\label{subsec:row-divisibility}
Let \(E\) be a uniform bundle on \(\PP^n\) of splitting type
\((0^a,1^b)\), where \(a,b\le r=n-2\), and let \(A,B\) be its incidence
factors. Suppose that all positive-degree Chern classes of both factors
are divisible by \(2^m\), with \(m\ge2\). For a nonzero integer
\(k\), its \(2\)-adic valuation \(v_2(k)\) is the unique integer \(a\ge0\)
such that \(k=2^a q\) with \(q\) odd. For instance, \(v_2(12)=2\).

For \(W=A\) or \(B\), the hypothesis gives \(c(W)-1=2^m H_W\)
for an integral Chow class \(H_W\).
For \(j\ge2\), write \(j=2^{v_2(j)}q\) with \(q\) odd. Then
\[
 \frac{(c(W)-1)^j}{j}=2^{jm-v_2(j)}\,\frac{H_W^j}{q}.
\]
Since \(q\) is a unit in \(\Ztwo\), every Schur coefficient on the
left is divisible by \(2^{jm-v_2(j)}\) in \(\Ztwo\).
Moreover, \(v_2(j)\le j-1\), since \(v_2(j)+1\le 2^{v_2(j)}\le j\).
Consequently,
\[
 jm-v_2(j)\ge jm-(j-1)=2m-1+(j-2)(m-1)\ge 2m-1.
\]
Thus every term of order \(j\ge2\) in \(\log c(W)\) is divisible
by \(2^{2m-1}\); the exponent bound is attained at \(j=2\).
The linear term is \(c(W)-1\). Its degree-\(d\) component
\(c_d(W)\) vanishes for \(d>r\) by the rank bound, so all high logarithmic coordinates have this latter
divisibility.
We can now state the splitting criterion.

\begin{theorem}\label{log:main}
Let \(n\ge4\). If a complex uniform bundle \(E\) on \(\PP^n\) of splitting type
\(\OO_L^a\oplus\OO_L(1)^b\), \(a,b\le n-2\), has incidence factors
satisfying \(c(A)\equiv c(B)\equiv1\pmod4\), then
\[
                     E\simeq\OO^a\oplus\OO(1)^b.
\]
\end{theorem}
\begin{proof}
Start with \(m=2\) by the assumed congruence modulo four. At each step,
subtract from \([E]\) the class of \(\OO^a\oplus\OO(1)^b\). The
difference belongs to \(V\), and this subtraction leaves every logarithmic
coordinate unchanged because both incidence logarithms of the split class
vanish. By Lemma~\ref{lem:row-inclusion}, the divisibility by \(2^{2m-1}\)
proved above for the high coordinates holds for the low ones as well.
Since \(\log c(W)-(c(W)-1)\) has the same divisibility, so does every
positive Chern coordinate of \(W=A,B\).

Set \(m_0=2\) and \(m_{k+1}=2m_k-1\). Thus \(m_k=1+2^k\) for
\(k\ge0\). Fix a Schur coefficient \(z\) of \(c_d(A)\) or \(c_d(B)\)
with \(d>0\). The congruence modulo four gives \(2^{m_0}\mid z\),
and the preceding step, applied to all the coordinates at each stage,
gives \(2^{m_k}\mid z\) for every \(k\). Since the Schur classes
form an integral basis, \(z\) is an integer. If \(z\ne0\), its
valuation \(v_2(z)\) is finite, contradicting \(2^{m_k}\mid z\)
as soon as \(m_k>v_2(z)\). Hence every such coefficient is zero.
In particular, \(c_1(B)=0\), and Proposition~\ref{prop:defect} gives
the asserted splitting.
\end{proof}

It remains to deduce the congruence modulo four from the rank bounds.

\section{The rank conditions modulo two}\label{sec:binary}
Let $n\ge4$, $N=2^{\lfloor\log_2 n\rfloor}$, $Q=2N$ and $r=n-2$.
For the balanced splitting type \((0^r,1^r)\), the ordered factors
\(B,A^\vee\) on \(G=\operatorname{Gr}(2,n+1)\) both have rank \(r\).
Let \(u,v\) be the Chern roots of \(U^\vee\). For any integers \(x,y\),
define the class
\[
 F_{x,y}:=D^xS^y\in A^*(G)\otimes\FF_2,\qquad
 D=(1+u)(1+v),\quad S=1+u+v.
\]
Here \(D=c(U^\vee)\) and \(S=c(\det U^\vee)\) modulo two. Both have
constant term one and nilpotent positive-degree part, so negative powers
are defined by inversion. The definition does not require a bundle \(E\).

For a bundle \(E\) of the balanced splitting type above, write
\([E]=\sum_{i=0}^n m_i[\OO(i)]\) and set
\(x=\sum_j j m_{2j}\) and \(y=\sum_j j m_{2j+1}\), summing over indices
in the chosen representative. Then
\[
 c(B)\equiv F_{x,y},\qquad c(A^\vee)\equiv F_{-y,-x}\pmod 2.
\]
Indeed, grouping the weights \(ku+(i-1-k)v\), \(0\le k<i\), by parity
gives \(D^j\) for \(i=2j\) and \(S^j\) for \(i=2j+1\).
For \(E^\vee(1)\), the line index becomes \(1-i\); the signed weights
for negative indices give exponents \(-y,-x\) for its positive factor
\(A^\vee\). Thus the degree-\(d\) components of these two classes
represent \(c_d(B)\) and \(c_d(A^\vee)\) modulo two. Since both bundles
have rank \(n-2\), a pair \((x,y)\) can come from such a bundle only
if both components vanish for every \(d>n-2\).

For the coefficient calculations, we work in the quotient ring
\(\FF_2[u,v]/(u^{n+1},v^{n+1})\), retaining precisely the monomials
\(u^iv^j\) with \(0\le i,j\le n\). This keeps all coefficients needed
for the Schur basis of \(G\); the quotient itself is not the Chow ring.
Since \(Q\) is a power of two and \(Q>n\), in this quotient, we have
\(D^Q=(1+u^Q)(1+v^Q)=1\) and \(S^Q=1+u^Q+v^Q=1\).
We may therefore choose exponent representatives \(0\le x,y<Q\).

Our aim is to classify the pairs satisfying both rank conditions
(Theorem~\ref{two}). We begin with the condition on \(F_{x,y}\) alone. Put
\[
 \mathcal R_n=\FF_2[u,v]/(u^{n+1},v^{n+1}),\qquad
 T_{x,y}=(u+v)D^xS^y\in\mathcal R_n .
\]
We call the set of exponent pairs $(i,j)$ with $0\le i,j\le n$ the box.
We say that $(x,y)$ passes the one-sided test if
\begin{equation}\label{eq:ellia-box}
 [u^iv^j]T_{x,y}=0
 \qquad(0\le i,j\le n,\quad i+j\ge n).
\end{equation}
Indeed, $(u-v)s_{i-1,j}=u^iv^j-u^jv^i$ for $i>j$. Thus, for
$0\le j<i\le n$, this coefficient is the Schur coefficient of
$s_{i-1,j}$ in $F_{x,y}$, of degree $i+j-1$. The Schur classes in
the rectangle form a basis, and shapes outside it vanish. In
characteristic two, $T_{x,y}$ is symmetric with zero diagonal
coefficients, so \eqref{eq:ellia-box} is precisely the rank condition
on $F_{x,y}$ alone.

The degree bound \(\deg(D^xS^y)\le 2x+y\) implies
\eqref{eq:ellia-box} throughout the triangle
\[
 \Delta_n=\{(a,b)\in\ZZ_{\ge0}^2:2a+b\le n-2\}.
\]

\begin{proposition}\label{prop:ellia-one}
For \(0\le x,y<Q\), the solution set of \eqref{eq:ellia-box} is
\[
 \begin{cases}
  \Delta_n\cup\bigl((N,N)+\Delta_n\bigr),&n=N,\\
  \Delta_n\cup\{(Q-1,Q-1)\},&n=Q-2,\\
  \Delta_n,&\text{otherwise}.
 \end{cases}
\]
\end{proposition}

\begin{proof}
Let $\tau(x,y)=(x+N,y+N)\bmod Q$, taking both residues in $[0,Q-1]$.
Since $Q=2N$, this translation is a fixed-point-free involution.
Thus the orbit of $(x,y)$ consists of $(x,y)$ and its translate
$\tau(x,y)$. As $u^{2N}=v^{2N}=0$ in $\mathcal R_n$, we have
\begin{equation}\label{eq:ellia-shift}
 D^NS^N=(1+u^N)(1+v^N)(1+u^N+v^N)=1+(uv)^N.
\end{equation}
Hence $T_{\tau(x,y)}=(1+(uv)^N)T_{x,y}$. The polynomials
$T_{x,y}$ and $T_{\tau(x,y)}$ have the same coefficients throughout
the strip $0\le i\le n$, $0\le j<N$, and in every total degree at
most $n$. The latter assertion follows since $T_{x,y}$ has zero
constant term and $2N>n$. We refer to the restriction of
\eqref{eq:ellia-box} to this strip as the strip condition.
In each orbit, choose the representative with $0\le x<N$. We first
determine which such representatives satisfy the strip condition.
This also tests all coefficients of total degree $n$, since $n<2N$
and $T_{x,y}$ is symmetric.

For each \(0\le i\le n\), the strip condition bounds the degree in
\(v\) of the coefficient of \(u^i\) after reduction modulo \(v^N\).
We extract two inequalities from this bound. Suppose first that
$x\le N-2$ or $y\le N-2$, and write $[d]_N$ for the least nonnegative
residue of $d$ modulo $N$. We claim that
\begin{align}
 \binom yi\equiv1\pmod2
 &\ \Longrightarrow\ i+[x+y-i]_N<n,\label{eq:ellia-left}\\
 \binom{y+1}{i-x}\equiv1\pmod2
 &\ \Longrightarrow\ i+[2x+y+1-i]_N<n.\label{eq:ellia-right}
\end{align}
Here and below, a binomial coefficient is zero if its lower index
lies outside the usual range.

To see where the two binomial coefficients come from, put $z=1+v$
and work modulo $v^N$. Then
$z^N=1$, and $1,z,\ldots,z^{N-1}$ form a basis of $\FF_2[v]/(v^N)$
because $z^d$ is monic of degree $d$ in $v$ for $0\le d<N$.
Thus the largest $d$ with nonzero $z^d$ coefficient is exactly the
$v$-degree of a nonzero row. Expand
\[
 T_{x,y}=(1+u)^xz^x\bigl((u+z)^{y+1}+(u+z)^y\bigr).
\]
The coefficient of $u^i$ modulo $v^N$ is
\begin{equation}\label{eq:ellia-row}
 \sum_{\ell=-1}^{x}
 \left(\binom{x}{\ell}\binom{y+1}{i-\ell}
       +\binom{x}{\ell+1}\binom{y}{i-\ell-1}\right)
       z^{[x+y+1-i+\ell]_N}.
\end{equation}
The two endpoint coefficients are $\binom yi$ and
$\binom{y+1}{i-x}$. If $x\le N-2$, all $x+2$ exponents are
distinct modulo $N$. If $x=N-1$, the only possible collision is
between the endpoints. In the present case, $y\le N-2<x$, so the
first requires $i\le y$ and the second requires $i\ge x$ to be
nonzero. Thus neither nonzero endpoint can be cancelled. The strip
condition requires the $v$-degree of row $i$ to be less than $n-i$,
with the zero row assigned degree $-\infty$. Applying this bound to
the two endpoints proves \eqref{eq:ellia-left} and \eqref{eq:ellia-right}.

These inequalities force $(x,y)\in\Delta_n$. Indeed, if $y\le n$,
then \eqref{eq:ellia-left} at $i=y$ gives $x+y<n$. We may therefore
apply \eqref{eq:ellia-right} at $i=x+y+1\le n$, which gives
$2x+y+1<n$.

If $y>n$, the row $i=y$ lies outside the box. We show that the
rows inside it already give a contradiction. Write $n=N+s$ and
$y=N+c$ with $0\le s<c<N$. For nonnegative integers $h,d$, write $h\preceq d$
if every binary digit equal to one in $h$ is also one in $d$.
Over $\FF_2$, we have
\[
 (1+t)^d=\prod_{j:\,d_j=1}(1+t^{2^j}),
 \qquad d=\sum_j d_j2^j.
\]
Thus $\binom dh$ is odd exactly when $h\preceq d$. Applying
\eqref{eq:ellia-left} at $i=c$ and $i=N$, respectively, gives
\[
 x+c<n,\qquad [x+c]_N<s.
\]
The second inequality rules out $s=0$ and forces $x+c\ge N$
since $c>s$. We claim $x\le s$. Indeed, if $x>s$, then $x+c<n$
implies $c\le N-2$.
Consequently, $c+1\preceq y+1$, and \eqref{eq:ellia-right} at
$i=x+c+1\le n$ yields $2x+c+1<n$, contradicting $x+c\ge N$
and $x>s$.

Let $k$ be the integer whose binary ones are the common ones of $x$
and $c$. Then $k\le x\le s$, and $x+c-k<N$ since $x+c-k$ is the
bitwise union of $x$ and $c$. In particular, $N+k\le n$ and
$N+k\preceq y$. Rule \eqref{eq:ellia-left} at $i=N+k$ gives
\[
 n>N+k+[x+c-k]_N=N+x+c\ge 2N,
\]
a contradiction.

The only representatives left to consider have $x=N-1$ and
$y\ge N-1$. Here the two endpoints may cancel, so we use the other
member of the orbit. Its first exponent is $Q-1$, and $D^{Q-1}=D^{-1}$
in $\mathcal R_n$. If $y=N+c$ with $0\le c<N$, this gives
\[
 T_{Q-1,c}=\frac{S^c}{1+u}+\frac{S^c}{1+v}.
\]
Its coefficient at $u^nv^c$ is one. The first summand contributes
one since $[v^c]S^c=1$, and the second has $u$-degree at most $c<n$.
This violates the common strip condition.

For $x=y=N-1$, use the other representative $(Q-1,Q-1)$. Within
the box $0\le i,j\le n$, we have
\begin{align}
 [u^iv^j]T_{Q-1,Q-1}
 &= [u^iv^j]\left(\frac{1}{(1+u)S}+\frac{1}{(1+v)S}\right)\notag\\
 &=\binom{i+j+1}{i}+\binom{i+j+1}{j}
 =\binom{i+j+2}{i+1}\quad\text{in }\FF_2.\label{eq:ellia-diag}
\end{align}
Indeed, the coefficient of $v^j$ in the first summand is
$(1+u)^{-j-2}$, and the other summand is symmetric to it.
In total degree $n$, the two representatives agree. Vanishing in
that degree requires all interior binomial coefficients of $n+2$
to be even. By the binary factorization above, $n+2$ must be a
power of two, hence $n=Q-2$.

Conversely, if $n=Q-2$ and $i+j\ge n$ in the box, the integers
$i+1,j+1$ are both less than $Q$ but have sum at least $Q$. They
must share a binary one, so the last binomial in \eqref{eq:ellia-diag}
is even. Indeed, at the lowest shared one, the sum has digit zero
while $i+1$ has digit one. Thus $(Q-1,Q-1)$ passes.

We are left with the orbits meeting $\Delta_n$ and, for $n=Q-2$,
one exceptional orbit. To pass from the strip to the full box, note that
every point of $\Delta_n$ has $x<N$ and passes by the degree bound
$\deg T_{x,y}\le 2x+y+1<n$. If $n=N$, the translate $\tau(x,y)$
of any passing pair $(x,y)$ also passes, since $(uv)^NT_{x,y}=0$
in $\mathcal R_n$. If $n>N$, the position $(N+1,N)$ lies in the
box and has total degree greater than $n$. By \eqref{eq:ellia-shift},
replacing $(x,y)$ by $\tau(x,y)$ changes the coefficient of
$u^{N+1}v^N$ by $[u^1v^0]T_{x,y}=1$. Thus, for $n>N$, a pair
$(x,y)$ and its translate $\tau(x,y)$ cannot both pass. This also distinguishes
the two members of the exceptional orbit and completes the proof.
\end{proof}

We now impose the second rank condition. Normalized duality acts on
the exponent pairs by
\[
 \sigma(x,y)=(-y,-x)\bmod Q.
\]
Thus the two rank conditions hold precisely when both \((x,y)\) and
\(\sigma(x,y)\) belong to the set described in
Proposition~\ref{prop:ellia-one}.

\smallskip\pagebreak[3]\begin{samepage}
\begin{theorem}
The homogeneous components of \(F_{x,y}=D^xS^y\) and
\(F_{-y,-x}=D^{-y}S^{-x}\) vanish in \(A^d(G)\otimes\FF_2\)
for every \(d>n-2\) if and only if \((x,y)\) belongs to the following list.\label{two}
\begin{enumerate}
\item $(0,0)$;
\item $(t,0)$ or $(0,Q-t)$ with $Q-n+2\le t\le\lfloor(n-2)/2\rfloor$;
\item additionally $(N,N)$ if $n=N$;
\item additionally $(1,1),(Q-1,Q-1)$ if $n=Q-2$.
\end{enumerate}
\end{theorem}
\begin{proof}
Suppose first that \(n>N\).
If either pair is the exceptional point \((Q-1,Q-1)\), then
\(n=Q-2\) and the other pair is \((1,1)\in\Delta_n\).
Otherwise, both pairs lie in \(\Delta_n\). If \(x,y>0\), adding the two degree bounds
would give
\[
 3Q+x-y\le 2(n-2),
\]
which is impossible since the left side exceeds $2Q$. Besides the
origin, the only possibilities are $(t,0)$ and its image $(0,Q-t)$.
They work exactly when $2t\le n-2$ and $Q-t\le n-2$.

If \(n=N\), the translation \(\tau(x,y)=(x+N,y+N)\bmod Q\) commutes
with \(\sigma\) and interchanges the two triangles
\(\Delta_N\) and \(\tau(\Delta_N)\).
Translate if necessary to put $(x,y)$ in $\Delta_N$. If exactly one
coordinate is zero, its image under $\sigma$ has one coordinate zero
and the other greater than $N$, so it lies in neither triangle.
If both are positive, the dual condition requires
$(N-y,N-x)\in\Delta_N$. Adding the two bounds gives
$3N+x-y\le 2(N-2)$, again impossible. This leaves $(0,0)$ and its
translate $(N,N)$, both of which pass.
\end{proof}
\end{samepage}

\begin{remark}
Take \(n=13\), so \(N=8\), \(Q=16\), and the rank bound is \(11\).
Since \(D^{16}=S^{16}=1\) in the quotient used for the coefficient test,
we first reduce both exponents modulo \(16\). On the first axis, a pair
\((t,0)\), with \(1\le t<16\), gives the two representatives \(D^t\) and
\(S^{16-t}\). Their degrees are at most \(2t\) and \(16-t\), respectively.
Both bounds are at most \(11\) when \(16-11\le t\le\lfloor 11/2\rfloor\),
so the interval in case (2) consists of \(t=5\) alone. This gives
\((5,0)\); interchanging the two factors gives \((0,-5)\equiv(0,11)\).
For comparison, \((6,0)\) fails the test. The coefficient of \(u^7v^6\)
in \((u+v)D^6\) is one, so the Schur class \(s_{6,6}\) occurs in degree
\(12>11\). Since \(13\) is neither \(N\) nor \(Q-2\), cases (3) and (4)
do not apply. Theorem~\ref{two} therefore leaves exactly
\((0,0),(5,0),(0,11)\) among the \(16^2\) residue pairs.
\end{remark}

\section{The rank conditions modulo four}\label{sec:four}
Let \(n\ge5\) and put \(N=2^{\lfloor\log_2 n\rfloor}\).
We treat the cases \(N<n<2N\) and \(n=N\) separately, using the
following notation in both.
Let \(u,v\) be the Chern roots of \(U^\vee\) on \(G=\Gr(2,n+1)\)
and put \(\ell=u+v,\ P=uv,\ D=(1+u)(1+v),\ S=1+\ell\).
For a bundle \(E\) of splitting type \((0^r,1^r)\), where \(r=n-2\),
write \([E]=\sum_{j=0}^n m_j[\OO(j)]\) in \(K^0(\PP^n)\) and set
\[
 x=\sum_k k m_{2k},\quad y=\sum_k k m_{2k+1},\quad
 \beta=\sum_k\binom{k}{2}m_{2k},\quad
 \delta=\sum_k\binom{k}{2}m_{2k+1}.
\]
For any tuple \(\mathbf t=(x,y,\beta,\delta)\in\ZZ^4\), define
\(C(\mathbf t)\in A^*(G)\otimes\ZZ/4\ZZ\) by
\begin{equation}\label{parity}
 C(\mathbf t):=D^xS^y
 \left(1+2\left[(\delta+y)\ell+\beta\frac{\ell^2}{D}
                                      +\delta\frac{\ell}{S}\right]\right).
\end{equation}
The change of line index \(j\mapsto1-j\) gives the normalized dual
tuple \(\mathbf t^\vee=(-y,-x,\delta+y,\beta+x)\).

\begin{definition}\label{def:rank-admissible}
A tuple \(\mathbf t\in\ZZ^4\) is \emph{rank-admissible modulo four}
if all Schur coefficients of \(C(\mathbf t)\) and \(C(\mathbf t^\vee)\)
in degrees \(n-1\le d\le2n-2=\dim G\) vanish modulo four.
\end{definition}

For a tuple arising from \(E\), we show below that
\(c(B)\equiv C(\mathbf t)\) and \(c(A^\vee)\equiv C(\mathbf t^\vee)\)
modulo four. Both bundles have rank \(n-2\), so rank-admissibility
is necessary. It imposes no vanishing in lower degrees and does not
guarantee the existence of a bundle realizing \(\mathbf t\).

If \(C\equiv C_{\rm ref}\pmod2\), write \(C\equiv C_{\rm ref}+2H\pmod4\).
For a fixed reference class \(C_{\rm ref}\), the integral Schur basis
determines \(H\) uniquely modulo two. We call \(H\) the \emph{half-correction}.
In degrees above \(n-2\) where \(C_{\rm ref}\) vanishes modulo four,
the rank test reduces to the vanishing of \(H\).

\subsection{Dimensions between consecutive powers of two}\label{subsec:between-powers}
Assume \(N<n<2N\). By \mbox{Theorem~\ref{two}}, the possible exponent pairs
modulo \(2N\) lie on the coordinate axes, with two exceptions when
\(n=2N-2\). We first determine the rank-admissible lifts modulo four
of the origin and the nonzero pairs on the coordinate axes. We then
show that neither of the two exceptional pairs \((1,1)\) and
\((-1,-1)\) admits such a lift.

\begin{theorem}\label{four:main}
Let \(\mathbf t=(x,y,\beta,\delta)\in\ZZ^4\). If \((x,y)=(0,0)\bmod 2N\),
rank-admissibility of \(\mathbf t\) forces
\[
 x=y=0\bmod4N,\qquad \beta=\delta=0\bmod2.
\]
In particular, any bundle giving rise to such a tuple satisfies
\(c(A)\equiv c(B)\equiv1\pmod4\).

If \((x,y)\equiv(0,t)\pmod{2N}\) with \(1\leq t<2N\), write \(q=2N-t\).
Then \(\mathbf t\) is rank-admissible modulo four if and only if
\[
 2N-n+2\leq q\leq\left\lfloor\frac{n-N-2}{2}\right\rfloor,\qquad
 (x,y)\equiv(0,t)\pmod{4N},\qquad \beta\equiv0\pmod2,
\]
with the additional requirement that \(\delta\equiv t\pmod2\) when
\(t=n-2\). For \(t<n-2\), \(\delta\) is unrestricted.

The criterion for the other coordinate axis follows by normalized duality.
In particular, if \(3n<5N+6\), no nonzero exponent pair on either
coordinate axis admits a rank-admissible lift modulo four.
\end{theorem}

\begin{proof}
We test the series for \(B\) and \(A^\vee\) separately.
The change of index \(i\mapsto1-i\) interchanges \(2k\) and
\(2(-k)+1\). Substituting in the four defining sums and using
\(\binom{-k}{2}=\binom{k}{2}+k\) gives
\(\mathbf t^\vee=(-y,-x,\delta+y,\beta+x)\). Thus one formula
suffices for both \(B\) and \(A^\vee\).

To derive \(c(B)\equiv C(\mathbf t)\) modulo four from the weights in
Section~\ref{subsec:incidence-map}, write each weight \(ju+(i-1-j)v\) as \(w+2e\), with
\(w\in\{0,u,v,\ell\}\). If \(i=2k\), the two weights with
\(j=2a,2a+1\), \(0\le a<k\), have \(w=v,u\), respectively, and the
same \(e=au+(k-1-a)v\). Summing \(e\) over either group gives
\(\binom{k}{2}\ell\). If \(i=2k+1\), the even group has \(w=0\)
and \(e=au+(k-a)v\) for \(0\le a\le k\); the odd group has \(w=\ell\)
and \(e=au+(k-1-a)v\) for \(0\le a<k\). Their sums are
\(\binom{k+1}{2}\ell\) and \(\binom{k}{2}\ell\), respectively.
For negative indices, these are oriented sums, with
\(\sum_{a=0}^{k-1}f(a)=-\sum_{a=k}^{-1}f(a)\) for \(k<0\).
This convention gives precisely the negative weights with their
signs from relative duality in Section~\ref{subsec:incidence-map}.

Now factor \(1+w+2e=(1+w)(1+2e/(1+w))\). Modulo four, products of
two corrections divisible by two vanish, so the correction inside
the parentheses of \eqref{parity} is computed by addition over
\(\FF_2\). The same rule applies to virtual multiplicities since
\((1+2z)^m=1+2mz\bmod4\) for every integer \(m\). The even groups
give leading factor \(D^x\) and contribute
\(\beta\ell((1+u)^{-1}+(1+v)^{-1})=\beta\ell^2/D\) inside the
brackets. The odd groups give \(S^y\) and contribute
\((\delta+y)\ell+\delta\ell/S\), since
\(\binom{k+1}{2}=\binom{k}{2}+k\). Combining these terms gives
exactly \(C(\mathbf t)\) in \eqref{parity}. This derivation applies equally
when \(n=N\).

In \((\ZZ/4\ZZ)[u,v]/(u^{n+1},v^{n+1})\), the power formula gives
\begin{equation}\label{base}
            D^{2N}=1+2\ell^N,\qquad
            S^{2N}=1+2(\ell^N+P^N).
\end{equation}
In fact, \((1+z)^{2N}=1+2z^N+z^{2N}\pmod4\);
when \(z=\ell\), the only nonzero middle term of \(\ell^{2N}\)
modulo four is \(2P^N\), and the endpoints are zero. All expressions
multiplied by two may be computed in characteristic two. The
integral Chow groups are free by their Schur basis.

For each legal shape \((i,j)\), \(0\le j\le i\le n-1\), the coefficient
of \(s_{i,j}\) in the Schur expansion of a symmetric polynomial \(F(u,v)\)
is the coefficient of
\(u^{i+1}v^j\) in \((u-v)F(u,v)\). This is the coefficient of \(u^iv^j\)
in \(F(u,v)\) minus that of \(u^{i+1}v^{j-1}\), with the latter taken as
zero when \(j=0\). In particular, \(\ell^{2N-2}\ne0\bmod2\) since
the coefficient at \((N-1,N-1)\) is
\(\binom{2N-1}{N-1}=1\bmod2\). Consequently, all its lower
powers are nonzero as well.

We first apply these coefficient tests when both exponents vanish
modulo \(2N\). Write \(x=2Nk,\ y=2Nl\bmod4N\), with \(k,l\in\{0,1\}\).
This loses no information since squaring either right-hand side of
\eqref{base} gives one modulo four. Here \(C_{\rm ref}=1\).
Substituting \eqref{base} into \eqref{parity} and using
\(\ell+\ell/S=\ell^2/S\) in characteristic two gives the half-correction
\[
     (k+l)\ell^N+lP^N+\beta\ell^2/D+\delta\ell^2/S .
\]
Duality interchanges \(k,l\) and \(\beta,\delta\).
At \((N-1,N-1)\), only the last term contributes. Its degree
\(2N-2\) component is \(\delta\ell^{2N-2}\), while that
of \(\ell^2/D\) is \(\ell^2 h_{2N-4}\), where
\(h_m=\sum_{a=0}^m u^av^{m-a}\).
Two applications of the Pieri rule starting from a single row
cannot produce a second row longer than two, whereas \(N-1\ge3\).
The remaining terms have different degrees. Since \(2N-2>n-2\),
this forces \(\delta=0\), and by duality \(\beta=0\). The legal
shape \((N,N)\) in forbidden degree \(2N\) now forces \(l=0\)
and on the dual side \(k=0\). This proves the first assertion.

We now turn to the nonzero pairs on the coordinate axes. By normalized
duality, we may assume \((x,y)\equiv(0,t)\pmod{2N}\), where
\(1\le t<2N\), and put \(q=2N-t\). We first bound \(t\) and \(q\)
using the two rank tests modulo~two.

The resulting classes are \(S^t\) and \(D^q\).
The case \(t=2N-1\) is impossible, since the degree \(2N-2\) term
of \(S^t\) is the nonzero class \(\ell^{2N-2}\).
For \(t\le2N-2\), the highest term \(\ell^t\)
is nonzero, so \(t\le n-2\). If \(N\le q\le2N-2\), the
coefficient of \(D^q\) at \((N,N)\) is one because \(\binom qN\) is
odd and \(\binom q{N-1}\) is even. If \(q=2N-1\), one has
\(D^q=D^{-1}=\sum h_j\bmod2\), whose degree \(n-1\) term is
nonzero. Thus \(q<N\), and its legal highest class at \((q,q)\)
forces \(2q\le n-2\). In particular,
\[
        3\le 2N-n+2\le q\le N-2,\qquad t=2N-q\ge N+2.
\]

These bounds make \((t-1,q)\) a legal Schur shape of degree
\(2N-1\). We use its coefficient to isolate \(\beta\).
Write \(x=2Nk,\ y=t+2Nl\bmod4N\). Since \(t\le n-2\), the reference
\(S^t\) has no terms above the rank bound. The half-correction is
\[
 S^t\left[(k+l)\ell^N+lP^N+\beta\ell^2/D+
                       \delta\ell^2/S+(t\bmod2)\ell\right].
\]
The terms with factors \(\delta\) and \(t\bmod2\) have degree
at most \(t+1<2N-1\), so neither contributes in degree \(2N-1\).
The \(P^N\) term starts in higher degree.
Any \(\ell^{2N-1}\) term has alternant \(\ell^{2N}=u^{2N}+v^{2N}\)
in characteristic two, which vanishes after truncation since \(2N>n\). Finally, in
\(\mathbb F_2[u,v]\), the identity
\[
             S^t=D K+u^t+v^t+1,\qquad\deg K\le t-2
\]
follows by evaluating the numerator at \(u=1\) and \(v=1\).
The two factors \(1+u,1+v\) are relatively prime.
Hence the alternant of the \(\beta\) coefficient at the relevant
degree is that of \(\ell^2(1+u^t+v^t)/D\). Since
\[
       \ell/D=(1+u)^{-1}+(1+v)^{-1}
                        =\sum_{j\ge1}(u^j+v^j),
\]
the coefficient at \(u^tv^q\) is one, solely from
\(u^t v^2 v^{q-2}\), since \(t>q\ge3\). Thus the coefficient of
\(s_{t-1,q}\) in the total class is \(2\beta\bmod4\).
By Definition~\ref{def:rank-admissible}, this forces \(\beta=0\bmod2\).

With \(\beta\) even, the coefficient of \(s_{N,N}\) in the two
half-corrections determines \(l\) and \(k\) in turn. On the first
side, the degree \(2N\) part of \(\ell^NS^t\) is a multiple of
\(\ell^{2N}=0\). Among the remaining terms, only \(lP^NS^t\) can
reach this degree. Since \(P^N=s_{N,N}\) and \(S^t\) has constant
term one, the coefficient is \(l\), so \(l=0\).
On the normalized dual side, write
\(-y=q-2N(l+1)\) and \(-x=-2Nk\), with the equalities taken modulo
\(4N\). In the correction multiplied by two, the signs of the high
bits do not matter. Formula \eqref{base} therefore gives the exponent
correction \((k+l+1)\ell^N+kP^N\). Substituting the two dual
binomial parameters in \eqref{parity} gives the remaining terms.
The reference is \(D^q\), and its half-correction is
\[
 D^q\left[(k+l+1)\ell^N+kP^N+
               (\delta+t)\ell^2/D+\beta\ell^2/S\right].
\]
The third term has degree \(\le2q\le n-2\) and the last
vanishes. Moreover, \(\ell^N D^q\) has zero coefficient at
\((N,N)\) because \(q\le N-2\). Neither \(u^Nv^N\) nor
\(u^{N+1}v^{N-1}\) can arise after multiplication by \(u^N+v^N\).
Thus the coefficient on the dual side is \(k\), so \(k=0\).

It remains to determine when the two rank tests hold with
\(k=l=\beta=0\bmod2\). On the dual side, only \(\ell^N D^q\)
can contribute above degree \(2q\).
If \(N+q>n-2\), its coefficient at the legal shape \((N-1,q+1)\)
is one because \(u^{N-1}v^{q+1}\) is absent while \(u^Nv^q\) occurs
once. If \(N+q\le n-2\), its highest term \(\ell^N P^q\) has
a nonzero coefficient at the legal shape \((N+q,q)\). Thus the dual
rank test holds exactly when \(N+2q\le n-2\), with sufficiency
following from the degree bound.

On the first side, the remaining correction has degree at most
\(t+1\), with degree-\(t+1\) term \((\delta+t)\ell^{t+1}\).
This degree exceeds the rank bound only when \(t=n-2\). In that
case, \(\ell^{t+1}\ne0\) by the central coefficient computed above,
so \(\delta\equiv t\bmod2\) is necessary and sufficient. If
\(t<n-2\), either parity works.

Collecting the bounds, \(t=2N-q\le n-2\) gives \(q\ge2N-n+2\),
while \(N+2q\le n-2\) gives the stated upper bound. Conversely,
assume these two inequalities, \(k=l=\beta=0\) modulo two, and the
endpoint condition just obtained. On the dual side, the reference and
all corrections then have degree at most \(N+2q\le n-2\). On the
first side, the reference has degree \(t\le n-2\), and the only possible
term above the bound, in degree \(t+1\), vanishes when the endpoint
condition applies. Both rank tests therefore hold. Normalized duality
exchanges the two axes. Finally, for the interval to be nonempty, one
must have \(2(2N-n+2)\le n-N-2\), or \(3n\ge5N+6\).
\end{proof}

\begin{theorem}\label{exception}
If \(n=2N-2\), neither \((x,y)=(1,1)\bmod2N\) nor
\((x,y)=(-1,-1)\bmod2N\) has a rank-admissible lift modulo four.
\end{theorem}
\begin{proof}
By normalized duality, choose the side on which both exponents are
\(-1\bmod2N\). Replacing \(u,v\) by \(-u,-v\) multiplies each
homogeneous component by a sign, so does not change any vanishing
test. The ordinary reference is now
\[
 F=\frac1{(1-u)(1-v)(1-u-v)}.
\]
By \eqref{parity} and \eqref{base}, all possible differences from
this reference are twice a linear combination over \(\mathbb F_2\) of
\[
 F\ell^N,\quad FP^N,\quad F\ell,\quad F\ell^2/D,\quad F\ell^2/S.
\]
Indeed, \(\ell/S=\ell+\ell^2/S\bmod2\).

We consider the Schur class \(s_{N-1,N-2}\), whose degree is
\(2N-3=n-1\). Since this degree exceeds the rank \(n-2\),
rank-admissibility requires its coefficient to vanish modulo four.
For any symmetric series \(R\), write
\[
\begin{aligned}
 \Lambda(R)&=[s_{N-1,N-2}]R=[u^Nv^{N-2}](u-v)R\\
 &=[u^{N-1}v^{N-2}]R-[u^Nv^{N-3}]R.
\end{aligned}
\]
Let \(F(i,j)\) denote the coefficient of \(u^iv^j\) in \(F\), taken as
zero if either index is negative. Summing the coefficients of
\((1-u-v)^{-1}\) over a rectangle and applying the hockey-stick
identity twice gives
\[
 F(i,j)=\binom{i+j+2}{j+1}-1\qquad(i,j\ge0).
\]
It follows that
\[
\begin{aligned}
 \Lambda(F)&=F(N-1,N-2)-F(N,N-3)\\
 &=\binom{2N-1}{N-1}-\binom{2N-1}{N-2}\equiv2\pmod4,
\end{aligned}
\]
where the last congruence follows from
\((1+z)^{2N-1}\equiv(1+z)^{-1}\pmod{(4,z^N)}\).

Let \(C\) denote the series associated with any lift on the chosen
side after the change of signs above. We may write
\(C\equiv F+2H\pmod4\), where \(H\) is an \(\FF_2\)-linear combination
of the five series above. Since \(\Lambda(F)\equiv2\pmod4\),
rank-admissibility would require \(\Lambda(H)\equiv1\pmod2\).
We show that \(\Lambda\) vanishes modulo two on each of the five
series. In the next four computations, we work over \(\FF_2\), where
\(u-v=\ell\) and \(F=(DS)^{-1}\).
\begin{itemize}
\item The lowest-degree term of \(FP^N\) has degree \(2N>2N-3\),
so \(\Lambda(FP^N)=0\). Since \(\ell^N=u^N+v^N\), we also have
\[
 \Lambda(F\ell^N)=0-F(0,N-3)=-(N-2)=0.
\]
\item Since \(S=1+\ell\), we have \(F\ell=F+D^{-1}\).
The congruence \(\Lambda(F)\equiv2\pmod4\) gives
\(\Lambda(F)=0\) in \(\FF_2\). Moreover,
\(D^{-1}=\sum_{j\ge0}h_j=\sum_{j\ge0}s_{j,0}\) contains only
one-row Schur classes. Hence \(\Lambda(F\ell)=0\).
\item Using \(F/D=SF^2\), we obtain
\(F\ell^2/D=\ell^2(1+\ell)F^2\). Consequently,
\[
 \Lambda\left(\frac{F\ell^2}{D}\right)
 =[u^Nv^{N-2}](\ell^3+\ell^4)F^2.
\]
Since \(F(u,v)^2=F(u^2,v^2)\), every monomial in \(\ell^3F^2\)
has odd total degree and therefore contributes nothing in degree
\(2N-2\). Writing \(M=N/2\) and using \(\ell^4=u^4+v^4\), we obtain
\[
\begin{aligned}
 \Lambda\left(\frac{F\ell^2}{D}\right)
 &=[u^Nv^{N-2}](u^4+v^4)F^2\\
 &=F(M-2,M-1)+F(M,M-3).
\end{aligned}
\]
Both terms vanish modulo two. Indeed, for nonnegative indices,
the corresponding binomial coefficients have upper index \(N-1\)
and are odd, since \((1+z)^{N-1}=1+z+\cdots+z^{N-1}\) over
\(\FF_2\). When \(N=4\), the second term is \(F(2,-1)=0\) by
our convention.
\item Finally, since \(\ell^2=1+S^2\), we have
\(F\ell^2/S=D^{-1}(1+S^{-2})\). As \(\Lambda(D^{-1})=0\), it
remains to consider \(D^{-1}S^{-2}\). We have
\[
 D^{-1}S^{-2}=DF^2=(1+u)(1+v)F(u^2,v^2).
\]
The parities of \(i\) and \(j\) determine which of the four terms
of \((1+u)(1+v)\) contributes to the coefficient of \(u^iv^j\).
Thus
\[
 [u^iv^j]D^{-1}S^{-2}
 =F\left(\left\lfloor\frac i2\right\rfloor,
          \left\lfloor\frac j2\right\rfloor\right).
\]
It follows that
\[
\begin{aligned}
 \Lambda\left(\frac{F\ell^2}{S}\right)
 &=F(M-1,M-1)-F(M,M-2)\\
 &=\left(\binom NM-1\right)-\left(\binom N{M-1}-1\right)=0,
\end{aligned}
\]
since all interior binomial coefficients of \(N\) are even.
\end{itemize}
By linearity, \(\Lambda(H)=0\) in \(\FF_2\).
Returning to coefficients modulo four, we obtain
\[
 \Lambda(C)\equiv\Lambda(F)+2\Lambda(H)\equiv2\pmod4,
\]
contradicting rank-admissibility in degree \(n-1\).
\end{proof}

\subsection{Dimensions that are powers of two}\label{sec:power-of-two}
Assume \(n=N\ge8\) and write \(h=\ell\).
By Theorem~\ref{two}, the parity exponents are
$x=Nk,\ y=Nl$ with $k\equiv l\equiv\epsilon\bmod2$. Put
$\kappa=(k+l)/2\bmod2$. Through Chow degree
$2N-2$, the mod-four base product is
\[
 D^xS^y=1+2\{\kappa h^N+\epsilon\,P^{N/2}(1+h^{N/2})\}.
\]
Indeed, $(1+z)^N=1+2z^{N/2}+z^N\bmod4$. Putting $Z=u^{N/2}$,
$W=v^{N/2}$ gives $D^N-S^N=2ZW(1+Z+W)$ through the indicated
degree. Either $2N$-th power is $1+2h^N$, and multiplication
of the difference by $S^N$ does not change it. In characteristic
two, \(ZW(Z^2+W^2)=0\) after truncation, since \(n=N\) and each
monomial contains either \(u^{3N/2}\) or \(v^{3N/2}\).
Writing \(k=2a+\epsilon\) and \(l=2b+\epsilon\), we have
\[
 D^xS^y=(D^{2N})^a(S^{2N})^b(D^NS^N)^\epsilon.
\]
Since \(\kappa\equiv a+b+\epsilon\pmod2\), the stated formula for
\(D^xS^y\) follows.

By the root formula \eqref{parity}, the remaining half-correction,
over $\mathbb F_2$, is $\beta_0 h^2/D+\delta_0 h^2/S$
(here $y$ is even, and $\beta_0,\delta_0$ are the statistics denoted there by $\beta,\delta$). At the legal shape $(N-1,N-1)$ of
degree $2N-2$, only $\delta_0 h^{2N-2}$ contributes. Indeed,
$1/D=\sum h_i(u,v)$ in characteristic two, and multiplying a
single row by $h^2$ cannot give second index above two.
The coefficient is $\binom{2N-1}{N-1}=1\bmod2$.
Thus $\delta_0=0$, and by the same test for the normalized dual
also $\beta_0=0$ (its odd statistic is $\beta_0+x=\beta_0\bmod2$).
In forbidden degree $3N/2$, the alternant of $P^{N/2}h^{N/2}$
at $u^Nv^{N/2+1}$ is odd because the term $v\cdot
(uv)^{N/2}u^{N/2}$ occurs once and the other three monomials have
different exponents. In particular, the corresponding Schur shape is legal. Hence $\epsilon=0$.
In forbidden degree $N$, the alternant of $h^N$ at $u^Nv$ is odd since $h^N=u^N+v^N\bmod2$, hence $\kappa=0$. The normalized dual has the same
vanishing bits, so both total classes are $1\bmod4$, as required.

\section{A rank obstruction modulo sixteen}\label{sec:sixteen}
Theorem~\ref{four:main} still allows nonzero exponent pairs on the
coordinate axes. To exclude them, we multiply \(c(B)\) or \(c(A^\vee)\)
by a symmetric polynomial depending on the pair. For fixed \(n\),
the rank bound forces the same Schur coefficient to vanish in
every product. We show that this coefficient is always congruent
to \(8\) modulo \(16\).

\begin{theorem}\label{th:balanced-congruence}
Let \(n\ge5\) and put \(r=n-2\). If \(E\) is a uniform bundle on
\(\PP^n\) of splitting type \((0^r,1^r)\), then its incidence factors
satisfy \(c(A)\equiv c(B)\equiv1\pmod4\).
\end{theorem}
\begin{proof}
Put \(N=2^{\lfloor\log_2 n\rfloor}\). The case \(n=N\) was settled in
Section~\ref{sec:power-of-two}. We may therefore assume that \(N<n<2N\).
By Theorems~\ref{two}, \ref{four:main} and~\ref{exception}, it remains
to exclude the case in which the exponent pair \((x_0,y_0)\) of \(E\)
lies on a coordinate axis and is nonzero modulo \(2N\). In this case,
Theorem~\ref{four:main} gives \(3n\ge5N+6\). Since \(n\le2N-1\),
we have \(N\ge9\), hence \(N\ge16\).

Theorem~\ref{four:main} gives two possibilities for \((x_0,y_0)\)
modulo \(4N\), interchanged by normalized duality. For the corresponding
value of \(q\), set
\[
 (E_0,C)=
 \begin{cases}
 (E,c(B)),&\text{if }(x_0,y_0)\equiv(q-2N,0)\pmod{4N},\\
 (E^\vee(1),c(A^\vee)),&\text{if }(x_0,y_0)\equiv(0,2N-q)\pmod{4N}.
 \end{cases}
\]
By Section~\ref{sec:two-rank-tests}, \(C\) is in each case the total
Chern class of the positive incidence factor of \(E_0\). Recall from
Section~\ref{sec:four} that \([E]=\sum_{j=0}^n m_j[\OO(j)]\) in
\(K^0(\PP^n)\). For the normalized dual, we use the expression
\([E^\vee(1)]=\sum_{j=0}^n m_j[\OO(1-j)]\), so the exponent pair
changes from \((x_0,y_0)\) to \((-y_0,-x_0)\). Thus the exponents
\((x,y)\) computed from the chosen expression for \([E_0]\) satisfy
\((x,y)\equiv(q-2N,0)\pmod{4N}\),
and we may write
\[
 x=q+2N\lambda,\qquad y=2N\mu,\qquad
 \lambda\ \text{odd},\quad \mu\ \text{even}.
\]

Put \(M=N/4\). By Theorem~\ref{four:main},
\[
 8M-n+2\le q\le\left\lfloor\frac{n-4M-2}{2}\right\rfloor.
\]
Since \(n\le8M-1\), we obtain \(3\le q\le2M-2\).
Substituting this upper bound for \(q\) into \(n\ge8M-q+2\)
gives \(n\ge6M+4\). Thus
\begin{equation}\label{eq:short-range}
 M\ge4,\qquad 3\le q\le2M-2,\qquad 6M+4\le n\le8M-1.
\end{equation}
To test all these values of \(q\) with the same Schur coefficient,
we multiply \(C\) by \(D^tS^3\), where
\[
 D=(1+u)(1+v),\qquad S=1+u+v,\qquad t=2M-2-q\ge0.
\]
Since \(x+t=2M-2+2N\lambda\), the factor \(D^t\) removes the dependence
of the exponent of \(D\) on \(q\). To see why three powers of \(S\)
suffice to clear the remaining denominators, we return to the weights.

Apply the weight formulas of Section~\ref{subsec:incidence-map} to the
above expression for \([E_0]\). Write each weight as \(L_i+2d_i\),
where \(L_i\in\{0,u,v,u+v\}\) and \(d_i\) is an integral linear form.
Let \(e_i\) denote the signed multiplicity of this weight.
We use the same symbol \(C\) for the Chow class and its symmetric
formal power series representative in \(\ZZ[[u,v]]\) obtained from
these weights. Grouping the factors \(1+L_i\) as in
Section~\ref{sec:binary} gives
\[
 C=D^xS^yR,\qquad
 R=\prod_i\left(1+\frac{2d_i}{1+L_i}\right)^{e_i}.
\]
Section~\ref{sec:two-rank-tests} allows us to read off all legal Schur
coefficients from this series.

Since \(M\) is a power of two, we have \((1+u)^M=1+u^M\),
\((1+v)^M=1+v^M\) and \(S^M=1+u^M+v^M\) modulo two.
For \(f,g\in\ZZ[[u,v]]\) and \(k\ge1\), the congruence
\(f\equiv g\pmod{2^k}\) implies \(f^2\equiv g^2\pmod{2^{k+1}}\).
Three successive squarings therefore give
\[
\begin{aligned}
 (1+u)^{2N}&\equiv(1+u^M)^8\pmod{16},\\
 (1+v)^{2N}&\equiv(1+v^M)^8\pmod{16},\\
 S^{2N}&\equiv(1+u^M+v^M)^8\pmod{16},
\end{aligned}
\]
where \(2N=8M\). All the series in these three congruences have
constant term one and are therefore units in \(\ZZ[[u,v]]\).
Hence the congruences remain valid upon raising both sides to
any integer power.

Applying the first two congruences with exponent \(\lambda\) and
the third with exponent \(\mu\), and using \(q+t=2M-2\), we obtain
\begin{align*}
 (u-v)D^tS^3C&\equiv H(u^M,v^M)\mathcal P(u,v)\pmod{16},\\
 H(z,w)&=(1+z)^{8\lambda}(1+w)^{8\lambda}(1+z+w)^{8\mu},\\
 \mathcal P(u,v)&=(u-v)D^{2M-2}S^3R.
\end{align*}
In the binomial expansion of \(R\), the term indexed by nonnegative
integers \(a_i\) with \(j=\sum_i a_i\) is
\[
 2^j\prod_i\binom{e_i}{a_i}\frac{d_i^{a_i}}{(1+L_i)^{a_i}}.
\]
The binomial coefficients are integers even when some \(e_i\) are
negative. Since each \(1+L_i\) divides \(DS\), the denominator divides
\(D^jS^j\). Modulo sixteen, only terms with \(j\le3\) contribute,
whereas modulo four only those with \(j\le1\) contribute. As
\(2M-2\ge3\), the factor \(D^{2M-2}S^3\) clears all these denominators.
Since \(\prod_i d_i^{a_i}\) has degree at most \(j\), each such term
contributes to \(\mathcal P\) in degrees at most
\(1+2(2M-2)+3+j=4M+j\). Hence
\begin{equation}\label{eq:short-deg}
 \deg(\mathcal P\bmod16)\le4M+3,\qquad
 \deg(\mathcal P\bmod4)\le4M+1.
\end{equation}

When a coefficient of \(H\) is divisible by four, its product with
\(\mathcal P\) modulo sixteen depends only on \(\mathcal P\bmod4\).
To use the sharper bound in \eqref{eq:short-deg}, we examine the
mixed coefficients \(H_{i,j}=[z^iw^j]H\). For \(1\le i,j\le7\),
we claim that
\begin{equation}\label{eq:short-grid}
 4\mid H_{i,j},\qquad 16\mid H_{i,j}\ \text{if \(i\) or \(j\) is odd},
 \qquad H_{6,4}\equiv8\pmod{16}.
\end{equation}
In \(\ZZ[z,w]/(z^8,w^8)\), we have
\[
 (1+z)^8\equiv1+2z^4,\qquad (1+w)^8\equiv1+2w^4\pmod4.
\]
Since \(\lambda\) is odd, raising these expressions to the power
\(\lambda\) leaves them unchanged modulo four. Moreover,
\((1+z+w)^8\equiv1\pmod2\) in this quotient. As \(\mu\) is even,
\((1+z+w)^{8\mu}\equiv1\pmod4\). Consequently,
\[
 H(z,w)\equiv1+2(z^4+w^4)\pmod4,
\]
so \(4\mid H_{i,j}\) throughout the indicated range.

Differentiating \(H\) with respect to \(z\) in \(\ZZ[[z,w]]\)
before truncating gives
\[
 iH_{i,j}=8\lambda[z^{i-1}w^j]\frac{H}{1+z}
          +8\mu[z^{i-1}w^j]\frac{H}{1+z+w}.
\]
Since \(H\equiv1\pmod2\) in the truncated ring and \(j>0\), we have
\[
 [z^{i-1}w^j]\frac{H}{1+z}
 \equiv[z^{i-1}w^j]\frac1{1+z}=0\pmod2.
\]
Since \(\mu\) is even, it follows that \(16\mid iH_{i,j}\).
Hence \(16\mid H_{i,j}\) whenever \(i\) is odd. By symmetry,
the same conclusion holds whenever \(j\) is odd.

Setting \((i,j)=(6,4)\) in the coefficient identity and dividing
by two over \(\ZZ\) gives
\[
 3H_{6,4}=4\lambda[z^5w^4]\frac{H}{1+z}
          +4\mu[z^5w^4]\frac{H}{1+z+w}.
\]
The congruences for \(H\) modulo four and modulo two give, respectively,
\[
\begin{aligned}
 [z^5w^4]\frac{H}{1+z}
 &\equiv2[z^5]\frac1{1+z}\equiv-2\pmod4,\\
 [z^5w^4]\frac{H}{1+z+w}
 &\equiv[z^5w^4]\frac1{1+z+w}
 =(-1)^9\binom94\equiv0\pmod2.
\end{aligned}
\]
Since \(\lambda\) is odd and \(\mu\) is even, we obtain
\(3H_{6,4}\equiv-8\lambda\equiv8\pmod{16}\).
As \(3\) is invertible modulo sixteen and \(3\cdot8\equiv8\pmod{16}\),
this gives \(H_{6,4}\equiv8\pmod{16}\), proving \eqref{eq:short-grid}.

We now isolate the contribution of \(H_{6,4}\) to the coefficient
of \(u^Iv^J\). Taking \(J=6M-1\) excludes \(H_{4,6}\).
To eliminate the terms with \(i+j\le8\) using \eqref{eq:short-deg}
and \eqref{eq:short-grid}, we choose the smallest even \(I\)
satisfying \(I+J>8M+(4M+1)\). This gives
\[
 I=6M+4,\qquad J=6M-1,\qquad I+J=12M+3.
\]
The parities of \(I-6M\) and \(J-4M\) will enter the final coefficient
calculation. By \eqref{eq:short-range}, \(0\le J<I\le n\), so the
shape \((I-1,J)\) is legal. The coefficient formula of
Section~\ref{sec:two-rank-tests} gives
\[
 [s_{I-1,J}]\,D^tS^3C
 =[u^Iv^J](u-v)D^tS^3C
 \equiv[u^Iv^J]H(u^M,v^M)\mathcal P\pmod{16}.
\]

Expanding \(H(u^M,v^M)\), we obtain
\[
 [u^Iv^J]H(u^M,v^M)\mathcal P
 =\sum_{i=0}^{\lfloor I/M\rfloor}
   \sum_{j=0}^{\lfloor J/M\rfloor}
   H_{i,j}[u^{I-iM}v^{J-jM}]\mathcal P.
\]
Since \(M\ge4\), we have \(\lfloor I/M\rfloor\le7\) and
\(\lfloor J/M\rfloor=5\). For \(i+j\le7\), the total degree of
\(u^{iM}v^{jM}\mathcal P\) modulo sixteen is at most
\(7M+(4M+3)=11M+3<I+J\). For \(i+j=8\), both indices are positive,
so \(4\mid H_{i,j}\) by \eqref{eq:short-grid}. We may therefore use
the bound for \(\mathcal P\bmod4\) in \eqref{eq:short-deg}, which
gives a total degree of at most \(8M+(4M+1)=12M+1<I+J\).
For \(i+j\ge9\), both indices are again positive, and
\eqref{eq:short-grid} shows that only even \(i\) and \(j\) can
contribute modulo sixteen. Under the bounds \(i\le7\) and \(j\le5\),
this leaves only \((i,j)=(6,4)\).

The remaining contribution is \(H_{6,4}[u^4v^{2M-1}]\mathcal P\).
Since \(H_{6,4}\equiv8\pmod{16}\), it suffices to show that
\([u^4v^{2M-1}]\mathcal P\) is odd. Both exponents are less than
\(2M\), so we may compute this coefficient in
\(\FF_2[u,v]/(u^{2M},v^{2M})\).
Put \(\ell=u+v\). In this ring, \(D^{2M}=1\) and \(R=1\), whence
\[
 \mathcal P=\ell S^3D^{-2}=(\ell+\ell^2)(S/D)^2.
\]
Both exponents in each monomial of \((S/D)^2\) are even, so only
\(v\) in \(\ell+\ell^2\) can contribute to \(u^4v^{2M-1}\).
Using \(S/D=1+uv/D\) and \(D^{-1}=\sum_{0\le a,b<2M}u^av^b\), we get
\[
 [u^4v^{2M-1}]\mathcal P
 =[u^2v^{M-1}]\frac SD
 =[uv^{M-2}]\frac1D=1
 \quad\text{in }\FF_2.
\]
Combining this with \eqref{eq:short-grid} gives
\[
 [s_{6M+3,6M-1}]\,D^tS^3C\equiv8\pmod{16}.
\]
Thus \(D^tS^3C\) has a nonzero component in Chow degree \(12M+2\).
Yet \(C\) is the total Chern class of a bundle of rank \(n-2\).
Since \(\deg D=2\), \(\deg S=1\) and \(t=2M-2-q\le2M-5\) by
\eqref{eq:short-range}, the degree in the Chow ring satisfies
\[
 \deg(D^tS^3C)\le n-2+2t+3
 \le8M+2(2M-5)=12M-10<12M+2.
\]
This contradiction excludes the remaining pairs and proves the theorem.
\end{proof}

\begin{proof}[Proof of Theorem~\ref{th:two}]
For \(n=3,4\), the total rank is at most \(2(n-2)\le n\).
The classical low-rank classification
\cite[Th.~3]{menegatti} leaves, besides sums of line bundles, only tangent or
cotangent twists in rank \(n\). Their splitting types have a degree repeated
\(n-1\) times, so they cannot occur.

For \(n\ge5\), Proposition~\ref{prop:balanced} reduces the proof to
the case \(a=b=n-2\). Theorem~\ref{th:balanced-congruence} gives
the congruence required by Theorem~\ref{log:main}, which yields
the splitting.
\end{proof}

\section{Conormal incidence and the reduction to two consecutive degrees}\label{sec:secants}
We now turn to the general splitting type. We first prove a geometric
lemma for families of subspaces and then apply it to the line filtration
to construct a subbundle of \(E\) or \(E^\vee\). We show that both the
subbundle and the quotient are uniform and conclude by induction on the rank.

\subsection{A secant lemma for families of subspaces}\label{subsec:secant-lemma}
Let \(X=\PP^d_{\mathbb C}\) and let \(V\) be an \(r\)-dimensional complex
vector space. Lemma~\ref{conormal} concerns families of subspaces of \(V\)
parametrized by \(X\) and makes no uniformity assumption.
In Section~\ref{sec:linefiltration}, we construct such families from
the line filtration of a uniform bundle \(E\). Recall the incidence
projection \(\pi\colon I\to\PP^n,\ (x,L)\mapsto x\). For a fixed point
\(x=[\lambda]\in\PP^n\), we take \(V=E_x\) and \(X=\pi^{-1}(x)\),
the space of lines through \(x\). The map
\(L=\PP(U_L)\mapsto U_L/\lambda\) identifies \(X\) with
\(\PP(\mathbb C^{n+1}/\lambda)\), so \(d=n-1\) and \(r=\rk E\).
Choose subbundles \(S\subset K\subset V\otimes\OO_X\), and set
\[
 s=\rk S>0,\quad b=\rk(K/S),\quad t=r-\rk K>0,
\]
so that \(r=s+b+t\). Write \(R=((V\otimes\OO_X)/K)^\vee\).
For each \(u\in X\), we have \(S_u\subset V\) and
\(R_u=(V/K_u)^\vee\subset V^\vee\). The subbundle inclusions induce the morphisms
\[
 \PP(S)\longrightarrow\PP(V),\quad (u,\lambda)\longmapsto\lambda,
 \qquad
 \PP(R)\longrightarrow\PP(V^\vee),\quad (u,\mu)\longmapsto\mu.
\]
Define \(Y\) and \(Z\) to be their respective images, that is,
\(Y=\bigcup_{u\in X}\PP(S_u)\) and \(Z=\bigcup_{u\in X}\PP(R_u)\).
Define $p_0,q_0$ by
\[
 \dim Y=s-1+p_0,\qquad \dim Z=t-1+q_0.
\]
Let \(g:X\to\Gr(s,V)\) be the morphism
\(u\mapsto S_u\). At \(u\in X\), the Grassmannian tangent space is
\(T_{S_u}\Gr(s,V)=\operatorname{Hom}(S_u,V/S_u)\).
Let \(\sigma\) be a section of \(S\) on an open neighbourhood \(U\)
of \(u\), and set \(v=\sigma(u)\in S_u\). The given subbundle
inclusion \(S\subset V\otimes\OO_X\) defines the composite
\[
 \widetilde\sigma:\ U\xrightarrow{\ \sigma\ }S|_U
 \lhook\joinrel\longrightarrow U\times V
 \xrightarrow{\ \mathrm{pr}_2\ }V .
\]
Thus \(\widetilde\sigma(y)\) is the vector \(\sigma(y)\in S_y\)
regarded as an element of the fixed space \(V\). To compute the
differential of \(g\), choose a complement \(V=S_u\oplus W\).
Let \(p:V\to S_u\) and \(q:V\to W\) be the two projections.
The restriction \(p|_{S_u}\) is the identity. Thus, after shrinking
\(U\) to the open set where the determinant of \(p|_{S_y}\) is nonzero,
we may define
\[
 A:U\longrightarrow\operatorname{Hom}(S_u,W),\qquad
 y\longmapsto A(y):=(q|_{S_y})\circ(p|_{S_y})^{-1}.
\]
This map is regular since the inverse matrix is regular on that open set.
For each \(a\in S_u\), the unique vector in \(S_y\) projecting to \(a\)
is \(a+A(y)a\). Thus \(S_y\) is the graph of \(A(y)\), and \(A(u)=0\)
since \(q|_{S_u}=0\).
Let \(\pi_u:V\to V/S_u\) be the quotient map and
\(\iota=\pi_u|_W:W\xrightarrow{\sim} V/S_u\).
To compute \(dg_u(\xi)\), choose a holomorphic curve \(y(t)\) with
\(y(0)=u\) and \(y'(0)=\xi\). In the graph chart, the coordinate of
\(g(y(t))=S_{y(t)}\) is the linear map \(A(y(t))\). Since \(A(u)=0\),
Taylor expansion gives \(A(y(t))=tB+O(t^2)\), where
\(B=(A\circ y)'(0)=dA_u(\xi)\). Thus \(B\) is the coordinate
representative of the tangent vector \(dg_u(\xi)\).
For fixed \(v\in S_u\), the vector of this graph with first component
\(v\) is exactly \(z(t)=v+A(y(t))v\). Consequently, \(z(0)=v\) and
\(z'(0)=B(v)\in W\). Under \(W\xrightarrow{\iota}V/S_u\), this says
\((dg_u(\xi))(v)=\iota(B(v))\).
Write \(\widetilde\sigma(y)=a(y)+A(y)a(y)\), where \(a(y)\in S_u\)
and \(a(u)=v\). The product rule and \(A(u)=0\) give
\[
 (d\widetilde\sigma)_u(\xi)=da_u(\xi)+(dA_u(\xi))(v).
\]
Since \(a\) takes values in the fixed vector space \(S_u\),
\(da_u(\xi)\in S_u=\ker\pi_u\). Applying \(\pi_u\) to both sides gives
\[
 \pi_u\bigl((d\widetilde\sigma)_u(\xi)\bigr)
 =\iota(B(v))=(dg_u(\xi))(v).
\]
For fixed \(\xi\), this class depends only on \(v\), not on the section chosen.
For Lemma~\ref{conormal}, we now assume in addition that
for every \(u\in X\) and \(\xi\in T_uX\), the composite
\[
 S_u \xrightarrow{\,dg_u(\xi)\,} V/S_u \longrightarrow V/K_u
\]
is zero. Equivalently, the image of \(dg_u(\xi)\) lies in
\(K_u/S_u\). Thus the subspace \(S_u\) may move to first order, but its
motion has no component transverse to \(K_u\).

\begin{lemma}\label{conormal}
Under the differential hypothesis above, assume \(b<d\). Then the following statements hold.
\begin{enumerate}
\item \(p_0+q_0\le b\).
\item For every pair \(u,v\in X\), even when \(u\ne v\), one has
\(S_u\subseteq K_v\) in \(V\).
\item At least one of the two sweeps \(Y,Z\) is a projective linear
space; specifically, \(Y\) is linear if \(2p_0\le d\), and \(Z\) is
linear if \(2q_0\le d\).
\end{enumerate}
\end{lemma}
\begin{proof}
Let $D=\PP(S)\times_X\PP(R)$, and map it to
$\PP(V)\times\PP(V^\vee)$. Its image lies in the conormal variety
of $Y$. To see this, consider the evaluation map
\(e:\PP(S)\to Y,\ (u,[v])\mapsto[v]\), with \(Y\) given its
reduced structure. Its source is smooth and irreducible because it is a
projective bundle over \(X=\PP^d\). Since \(Y\) is its image, \(Y\)
is irreducible and \(e\) is dominant. Over \(\mathbb C\), generic
smoothness applied over the smooth locus \(Y_{\rm sm}\) gives a
dense open subset \(Y^\circ\subset Y_{\rm sm}\) over which \(e\)
is smooth. Thus, at every \(z=(u,[v])\in e^{-1}(Y^\circ)\), the
tangent sequence of this smooth morphism is
\[
 0\longrightarrow T_z(e^{-1}([v]))\longrightarrow T_z\PP(S)
 \xrightarrow{\,de_z\,} T_{[v]}Y\longrightarrow 0 .
\]
In particular, at a general \(z\), every tangent direction to \(Y\)
at \([v]\) comes from a tangent direction to \(\PP(S)\) at \(z\).
Let \(\widehat Y\subset V\) be the affine cone over \(Y\). Away from
the zero section, the evaluation map
\(\widehat e:S^\times\to\widehat Y\setminus\{0\}\),
\((y,w)\mapsto w\), is the base change of \(e\) along
\(w\mapsto[w]\). Indeed, a point of the fibre product is precisely a pair
\((y,w)\) with \(0\ne w\in S_y\). Thus \(\widehat e\) is smooth
at \((u,v)\) whenever \(e\) is smooth at \((u,[v])\), and its
differential surjects onto \(T_v\widehat Y\).

In the graph coordinates above, \(\widehat e(y,a)=a+A(y)a\).
Since \(A(u)=0\), its differential at \((u,v)\) is
\[
 (\xi,\eta)\longmapsto \eta+(dA_u(\xi))(v),
 \qquad \xi\in T_uX,\quad \eta\in S_u .
\]
The fibre term \(\eta\) lies in \(S_u\subset K_u\); it includes the
radial direction \(\eta=v\). Modulo \(S_u\), the second term equals
\((dg_u(\xi))(v)\), which lies in \(K_u/S_u\) by hypothesis.
Hence the whole image lies in \(K_u\). By surjectivity, this gives
\(T_v\widehat Y\subseteq K_u\). Now \(R_u=(V/K_u)^\vee\) is the
annihilator of \(K_u\), so every covector in \(R_u\) vanishes on
\(T_v\widehat Y\). In particular, \(Y\ne\PP(V)\), since otherwise
\(T_v\widehat Y=V\) could not be contained in \(K_u\ne V\).

Let \(C_Y\subset\PP(V)\times\PP(V^\vee)\) be the conormal variety. By definition,
it is the closure of the pairs \(([v],[\alpha])\) with
\([v]\in Y_{\rm sm}\) and \(\alpha|_{T_v\widehat Y}=0\).
Write \(F:D\to\PP(V)\times\PP(V^\vee)\) for the map above.
The calculation shows that \(F(u,[v],[\alpha])\in C_Y\) whenever
\([v]\in Y^\circ\). These triples form a dense open subset of \(D\) because
the projection \(D\to\PP(S)\) is a projective bundle, and
\(e^{-1}(Y^\circ)\) is nonempty and open in the irreducible base.
Thus \(F^{-1}(C_Y)\) is closed and contains a dense subset of \(D\),
so \(F(D)\subseteq C_Y\).

Put \(m=\dim Y\). At a smooth point \([v]\), the vector space
\(T_v\widehat Y\) has dimension \(m+1\) because the punctured cone over
\(Y_{\rm sm}\) is locally a product with \(\mathbb C^\times\).
The hyperplanes containing the embedded projective tangent space
are therefore parametrized by \(\PP((V/T_v\widehat Y)^\vee)\),
of dimension \(r-(m+1)-1=r-m-2\). These fibres form a projective
bundle over \(Y_{\rm sm}\), of dimension \(m+(r-m-2)=r-2\).
Taking its closure does not change the dimension, so \(\dim C_Y=r-2\).

Here are details of the dimension argument, including when a
sweep is singular. For $0\le i\le p_0$ and a general linear space
$\Lambda\subset\PP(V)$ of codimension $s-1+i$, put
\[
 D_\Lambda=\{u\in X:\PP(S_u)\cap\Lambda\ne\varnothing\}.
\]
This is nonempty by $\dim Y\ge s-1+i$. Its codimension is at most
$i$. Indeed, the Schubert condition on $\Gr(s,V)$ for meeting $\Lambda$
has codimension $i$. To see the latter, count an intersection line
in vector notation and an $s$-plane containing it; a general
intersecting plane meets the vector space of $\Lambda$ in precisely
one dimension. For $i=0$, the condition is automatic. Pullback via
any morphism from $X$ has codimension at most $i$ when nonempty. To see this,
intersect its graph and the product of $X$ with this Schubert
variety in the smooth variety $X\times\Gr(s,V)$.
The same facts apply to a general $\Theta\subset\PP(V^\vee)$
of codimension $t-1+j$, $0\le j\le q_0$.

Suppose $p_0+q_0>b$. Set $i=\min\{p_0,b+1\}$ and $j=b+1-i$.
Then $0\le i\le p_0$ and $0\le j=\max\{0,b+1-p_0\}\le q_0$,
since $p_0+q_0\ge b+1$ by integrality. Thus $i+j=b+1\le d$,
where the last inequality uses $b<d$. The projective dimension theorem on $X$ shows that
$D_\Lambda$ meets $D_\Theta$. Hence the image of $D$ meets
$\Lambda\times\Theta$. This is impossible because its dimension is at
most $r-2$, and the product of general linear spaces here has
codimension $s+t-2+i+j=r-1$. The general-position assertion
follows by counting, for each pair of points, the independent
conditions on the two linear spaces to contain them.

Now fix $y\in Y$. The closed locus
$X_y=\{u:y\in\PP(S_u)\}$ is the fibre of $\PP(S)\to Y$ since
the marked line $y$ is fixed. By the fibre dimension theorem, for
every \(y\in Y\), one has
\[
 \dim X_y\ \ge\ \dim\PP(S)-\dim Y
 =(d+s-1)-(s-1+p_0)=d-p_0.
\]
Similarly, $X_z=\{v:z\in\PP(R_v)\}$ has
dimension at least $d-q_0$ for $z\in Z$. Since \(p_0+q_0\le b<d\),
the projective dimension theorem gives \(X_y\cap X_z\ne\varnothing\)
for every \((y,z)\in Y\times Z\). Simultaneous pairs are incident, so every $z\in Z$
annihilates every $y\in Y$, which is exactly $S_u\subset K_v$
for independent directions.

Suppose now that \(2p_0\le d\), and take any two distinct points
\(y_1=[v_1]\) and \(y_2=[v_2]\) of \(Y\). To put them in a single
\(\PP(S_u)\), we need a common point of \(X_{y_1}\) and \(X_{y_2}\).
These are nonempty closed subsets of \(X=\PP^d\), and
\[
 \dim X_{y_1}+\dim X_{y_2}\ \ge\ 2(d-p_0)\ \ge\ d.
\]
The projective dimension theorem therefore gives a point
\(u\in X_{y_1}\cap X_{y_2}\), including when \(2p_0=d\).
By definition of the two loci, \(v_1,v_2\in S_u\); hence their
entire joining line \(\PP(\langle v_1,v_2\rangle)\) lies in
\(\PP(S_u)\subset Y\). To see why this makes \(Y\) linear, let
\(\widehat Y=\bigcup_{u\in X}S_u\subset V\) be its affine cone.
Any two linearly independent vectors in \(\widehat Y\) belong to
one \(S_u\) by the argument just given, so all their linear
combinations lie in \(\widehat Y\). The same holds for dependent
vectors since the cone contains zero and is closed under scalars.
Thus \(\widehat Y\) is a vector subspace and \(Y=\PP(\widehat Y)\).
Applying the argument to \(R\) in place of \(S\) proves that \(Z\)
is linear if \(2q_0\le d\). At least one of these bounds holds,
since otherwise \(p_0+q_0>d\), contrary to \(p_0+q_0\le b<d\).
\end{proof}

\subsection{Construction of a subbundle from the line filtration}\label{sec:linefiltration}

Let \(\pi\colon I\to\PP^n\) and \(\rho\colon I\to G=\Gr(2,n+1)\) be the
projections from the incidence variety of pairs \((x,L)\) with \(x\in L\).
Let \(E\) be a uniform vector bundle on \(\PP^n\) with degrees
\(e_1<\cdots<e_k\) and multiplicities \(m_1,\ldots,m_k\).
On each \(\rho\)-fibre, the summands of degree at least \(e_i\) form
a canonical subbundle. These subbundles give a filtration of \(\pi^*E\)
on \(I\). Indeed, we evaluate sections after twisting by the negative
of the largest degree, twist back, and repeat on the quotient.
At each stage the dimensions of the cohomology groups on the lines
are constant, so base change applies and evaluation has constant rank.
The graded factors are \(\pi^*\OO(e_i)\otimes\rho^*A_i\), with
\(\rk A_i=m_i\).

Fix a filtration term \(S'\subset\pi^*E\). At \(z=(x,L)\), a tangent
vector to the fibre of \(\pi\) varies the line \(L\) through \(x\) while
keeping \(x\) fixed. Thus \(S'_z\) varies inside the fixed vector
space \(E_x\). To measure this variation, let \(p:\pi^*E\to\pi^*E/S'\)
be the quotient and \(d_\pi:\OO_I\to\Omega^1_{I/\PP^n}\) the relative
differential, which kills functions pulled back from \(\PP^n\).
The relative second fundamental form of \(S'\) is the sheaf morphism
\[
 \beta_{S'}:S'\longrightarrow(\pi^*E/S')\otimes\Omega^1_{I/\PP^n}.
\]
To define its value on sections, choose a frame \(u_1,\ldots,u_r\) of
\(E\) on an open neighbourhood \(U\) of \(x\), and put
\(\widetilde u_j=\pi^*u_j\). For any open \(W\subset\pi^{-1}(U)\)
and any \(\sigma=\sum_j f_j\widetilde u_j\in\Gamma(W,S')\), set
\[
 \beta_{S'}(\sigma)=\sum_j p(\widetilde u_j)\otimes d_\pi f_j.
\]
This formula is independent of the frame because every entry of a pulled-back
change-of-frame matrix has relative differential zero. For any local
function \(a\) on \(I\), the product rule gives
\[
 \beta_{S'}(a\sigma)=a\,\beta_{S'}(\sigma)+p(\sigma)\otimes d_\pi a
                    =a\,\beta_{S'}(\sigma),
\]
since \(\sigma\) is a section of \(S'\). Thus \(\beta_{S'}\) is a
morphism of \(\OO_I\)-modules, so its value at \(z\) depends only on
\(\sigma(z)\). Write \(p_z:E_x\to E_x/S'_z\) for the quotient.
Since \(\widetilde u_j(z)=u_j(x)\), the formula on the fibre reads
\[
 (\beta_{S'})_z(\sigma(z))
 =\sum_j p_z(u_j(x))\otimes(d_\pi f_j)_z.
\]
For \(\xi\in T_z(\pi^{-1}(x))\), contraction on the second factor
sends \(q\otimes\omega\) to \(\omega(\xi)q\). By definition of the
relative differential, \((d_\pi f_j)_z(\xi)=\xi(f_j)\), the derivative
of \(f_j\) along the fibre. Hence the contracted value is
\[
 \sum_j \xi(f_j)\,p_z(u_j(x))
 =p_z\!\left(\sum_j \xi(f_j)u_j(x)\right).
\]
By the description of the Grassmannian tangent space in
Section~\ref{subsec:secant-lemma}, this is the derivative of the map
\(L\mapsto S'_{(x,L)}\) in the direction \(\xi\), evaluated at
\(\sigma(z)\).

We next compute \(\Omega^1_{I/\PP^n}\) on a \(\rho\)-fibre.
Write \(V=\mathbb C^{n+1}\) and let \(x=[\lambda]\in L=\PP(U_L)\).
Under the identification \(X_x=\pi^{-1}(x)=\PP(V/\lambda)\),
the point \((x,L)\) corresponds to \(U_L/\lambda\). Hence
\[
 T_{(x,L)}X_x
 =\operatorname{Hom}\bigl(U_L/\lambda,(V/\lambda)/(U_L/\lambda)\bigr)
 =\operatorname{Hom}(U_L/\lambda,V/U_L).
\]
As \(x\) varies on \(L\), the space \(V/U_L\) is fixed, whereas
\(U_L/\lambda\) is the fibre of the quotient line bundle
\((U_L\otimes\OO_L)/\OO_L(-1)\simeq\OO_L(1)\).
Dualizing, we obtain
\[
 \Omega^1_{I/\PP^n}|_{\rho^{-1}(L)}\simeq\OO_L(1)^{\oplus(n-1)}.
\]

We first use this calculation to descend a filtration term to
\(\PP^n\) when two successive degrees differ by at least two.
\begin{lemma}\label{lem:gap-descent}
Suppose that \(e_{j+1}-e_j\ge2\) for some \(1\le j<k\).
Let \(S_j\subset\pi^*E\) be the filtration term corresponding to the
degrees \(e_{j+1},\ldots,e_k\). Then \(S_j=\pi^*F_j\) for a subbundle
\(F_j\subset E\) on \(\PP^n\). On every line \(L\), we have
\[
 F_j|_L\simeq\bigoplus_{i=j+1}^k\OO_L(e_i)^{\oplus m_i},
 \qquad
 (E/F_j)|_L\simeq\bigoplus_{i=1}^j\OO_L(e_i)^{\oplus m_i}.
\]
\end{lemma}
\begin{proof}
On \(\rho^{-1}(L)\), the component of \(\beta_{S_j}\) from a summand
of degree \(e_i\) in \(S_j\) to a summand of degree \(e_h\) in
\(\pi^*E/S_j\) has coefficients in \(\OO_L(e_h-e_i+1)\).
For \(h\le j<i\), we have \(e_h-e_i+1\le e_j-e_{j+1}+1\le-1\).
Thus \(\beta_{S_j}\) vanishes on every \(\rho\)-fibre and hence on \(I\).
For each \(x\), the classifying map \(L\mapsto(S_j)_{(x,L)}\)
on \(X_x\) has zero differential. Since \(X_x\) is connected and
the ground field has characteristic zero, this map is constant.
Pulling \(S_j\) back along local sections of \(\pi\) therefore gives
subbundles of \(E\) that agree on overlaps. They glue to a subbundle
\(F_j\) with \(S_j=\pi^*F_j\). On \(\rho^{-1}(L)\simeq L\), the
definition of \(S_j\) identifies \(F_j|_L\) with the sum of the
terms of degrees \(e_{j+1},\ldots,e_k\) in \(E|_L\).
Since \(E/F_j\) is locally free, \(0\to F_j\to E\to E/F_j\to0\)
remains exact on \(L\). Thus \((E/F_j)|_L\simeq (E|_L)/(F_j|_L)\)
is the direct sum of the remaining terms of degrees
\(e_1,\ldots,e_j\).
\end{proof}

For consecutive degrees \(e\) and \(e-1\), the corresponding
coefficients of the relative second fundamental form are sections
of \(\OO_L\). The same calculation still gives vanishing in all
degrees below \(e-1\), which allows us to apply Lemma~\ref{conormal}.
\begin{proposition}\label{prop:subbundle}
Let \(E\) be a uniform vector bundle on \(\PP^n\) with at least three
distinct degrees, all consecutive. Fix an interior degree of
multiplicity \(b<n-1\). After replacing \(E\) by \(E^\vee\) and the
chosen degree by its negative if necessary, write \(e-1\) for the
chosen degree. Let \(S\subset K\) be the terms of the filtration
of \(\pi^*E\) corresponding to degrees at least \(e\) and at least
\(e-1\), respectively.
Then there exists a subbundle \(H\subset E\) such that, for every
\(x\in\PP^n\),
\[
 \PP(H_x)=\bigcup_{L\ni x}\PP(S_{(x,L)}).
\]
Moreover, on \(I\), we have
\begin{equation}\label{sandwich}
 S\ \subseteq\ \pi^*H\ \subseteq\ K .
\end{equation}
Writing \(s=\rk S\) and \(w=\rk H\), we have
\(0<s\le w\le s+b<\rk E\).
\end{proposition}
\begin{proof}
For the original bundle \(E\), write \(a\) for the chosen degree.
Let \(S\) and \(K\) be the filtration terms for degrees at least
\(a+1\) and at least \(a\), respectively, and set \(s=\rk S\).
On every \(\rho\)-fibre, the degrees in \(S\) are at least \(a+1\)
and those in \(\pi^*E/K\) are at most \(a-1\).
Thus the same degree calculation as in the proof of
Lemma~\ref{lem:gap-descent} shows that the composite
\[
 S\xrightarrow{\ \beta_S\ }(\pi^*E/S)\otimes\Omega^1_{I/\PP^n}
 \longrightarrow(\pi^*E/K)\otimes\Omega^1_{I/\PP^n}
\]
vanishes. On each \(X_x\simeq\PP^{n-1}\), the pair \(S\subset K\)
therefore satisfies the differential hypothesis of Lemma~\ref{conormal}.
Since \(\rk(K/S)=b<n-1\), the lemma applies.

Write \(Y_x,Z_x\) for the two sweeps of Lemma~\ref{conormal}.
We claim that the integers \(p_0,q_0\) are independent of \(x\).
Indeed, \(\PP_I(S)\to\PP^n\) is a smooth projective family with
fibres of dimension \(m=n-1+s-1\). Let \(\xi\) be the tautological
hyperplane class on \(\PP_I(S)\), pulled back from \(\PP_{\PP^n}(E)\),
and let \(h\) be an ample divisor on \(\PP_I(S)\).
The degrees of \(\xi^j h^{m-j}\) on the fibres are constant, since
the fibres are flat pullbacks of rationally equivalent points of
\(\PP^n\). On the fibre over \(x\), the class \(\xi\) is pulled back
from \(\PP(E_x)\). Intersecting with general hyperplanes there and
then with \(h^{m-j}\) shows that the largest \(j\) for which this
degree is positive is \(\dim Y_x\). Thus \(p_0=\dim Y_x-s+1\) is
constant. The same argument applied to \(K^\perp=(\pi^*E/K)^\vee\)
gives the constancy of \(q_0\).

Put \(d=n-1\). If \(2p_0\le d\), Lemma~\ref{conormal} shows that
\(Y_x\) is linear for every \(x\). If \(2p_0>d\), then
\(p_0+q_0\le b<d\) gives \(2q_0<d\), so \(Z_x\) is linear for
every \(x\). In the latter case, we pass to \(E^\vee\).
Indeed, the corresponding terms of the dual filtration are
\[
 K^\perp\subset S^\perp\subset\pi^*(E^\vee),\qquad
 S^\perp/K^\perp\simeq(K/S)^\vee,
\]
where \(S^\perp=(\pi^*E/S)^\vee\). The degrees below \(a\) become
the degrees above \(-a\) in the dual. Thus the upper term is
\(K^\perp\), whose sweep is precisely \(Z_x\), and \(p_0,q_0\)
are interchanged.

The same choice works for every \(x\) since \(p_0,q_0\) are constant.
We now write \(E\) for the chosen bundle, \(e-1\) for the corresponding
degree \(a\) or \(-a\), and \(S\subset K\) for the corresponding
filtration terms, with \(s=\rk S\). Define
\[
 H_x:=\sum_{L\ni x} S_{(x,L)}\subset E_x .
\]
Since \(Y_x=\bigcup_{L\ni x}\PP(S_{(x,L)})\) is already a projective
linear space, \(\PP(H_x)=Y_x\). In particular,
\(\dim H_x=1+\dim Y_x=s+p_0=:w\) is independent of \(x\).

To see that the \(H_x\) form a subbundle of \(E\), fix \(x\)
and choose a basis \(v_1,\ldots,v_w\) of \(H_x\).
For each \(i\), choose \(L_i\ni x\) with \(v_i\in S_{(x,L_i)}\)
and a point \(a_i\in L_i\setminus\{x\}\). The map
\[
 \tau_i:\PP^n\setminus\{a_i\}\longrightarrow I,\qquad
 y\longmapsto (y,\overline{ya_i}),
\]
is a section of \(\pi\) through \((x,L_i)\). Indeed, for \(y=[Y]\)
and \(a_i=[A_i]\), the line \(\overline{ya_i}\) has Pl\"ucker
coordinates \([Y\wedge A_i]\), which are regular for \(y\ne a_i\).
Since \(\pi\circ\tau_i=\mathrm{id}\), pulling back \(S\subset\pi^*E\)
along \(\tau_i\) gives a subbundle \(\tau_i^*S\) of \(E\) on this
open set. Its fibre at \(y\) is \(S_{(y,\overline{ya_i})}\).

Choose a common open neighbourhood \(U\) of \(x\), disjoint from
\(\{a_1,\ldots,a_w\}\), on which \(E\) and all the \(\tau_i^*S\)
are trivial. For each \(i\), choose a local frame
\(t_{i1},\ldots,t_{is}\) of \(\tau_i^*S\) on \(U\).
Since \(\tau_i(x)=(x,L_i)\), we have \(v_i\in(\tau_i^*S)_x\).
We can therefore write
\[
 v_i=\sum_{\alpha=1}^s c_{i\alpha}t_{i\alpha}(x),
 \qquad c_{i\alpha}\in\mathbb C.
\]
Keeping these coefficients fixed, define
\[
 h_i(y):=\sum_{\alpha=1}^s c_{i\alpha}t_{i\alpha}(y)
 \ \in\ S_{(y,\overline{ya_i})}\subseteq H_y,\qquad y\in U.
\]
Thus \(h_i\) is a regular section of \(E|_U\) with \(h_i(x)=v_i\).
This construction uses only the subbundles \(\tau_i^*S\) and does
not assume that the spaces \(H_y\) already form a subbundle.

In a local frame of \(E\) on \(U\), let \(M\) be the matrix with
columns \(h_1,\ldots,h_w\). Since \(v_1,\ldots,v_w\) form a basis
of \(H_x\), some \(w\) rows of \(M\), indexed by \(J\), give a
square matrix \(M_J\) with \(\det M_J(x)\ne0\). Shrinking \(U\),
we may assume that \(\det M_J\) is nowhere zero on \(U\).
Let \(P_J\) be the projection onto the coordinates indexed by \(J\).
Then \(P_JM=M_J\), so
\[
 (M_J^{-1}P_J)M=I_w .
\]
Thus \(M\colon\OO_U^w\to E|_U\) has a regular left inverse, and
its image is a direct summand of rank \(w\). At each \(y\in U\),
the columns of \(M(y)\) lie in \(H_y\). Since \(\dim H_y=w\),
they form a basis of \(H_y\).

To see that these local subbundles agree on overlaps, let \(N\)
be the matrix obtained from a second choice of sections, expressed
in the same local frame of \(E\). At each point \(y\) of the overlap,
the columns of \(M(y)\) and \(N(y)\) are bases of the same space
\(H_y\). There is therefore a unique invertible matrix \(C(y)\)
such that \(N(y)=M(y)C(y)\). Taking the rows indexed by \(J\)
and writing \(N_J=P_JN\), we obtain
\[
 C(y)=M_J(y)^{-1}N_J(y).
\]
Thus \(C=M_J^{-1}N_J\) is regular on the overlap and
\(\det C\) is nowhere zero. Since the overlap is reduced, the
fibrewise equality gives \(N=MC\). The images of \(M\) and \(N\)
therefore agree, and the local subbundles glue to a subbundle
\(H\subset E\) with the prescribed fibres.

Finally, fix \(x\) and a line \(L'\) through \(x\).
By Lemma~\ref{conormal}, \(S_{(x,L)}\subseteq K_{(x,L')}\) for
every line \(L\) through \(x\). Taking the span over \(L\) gives
\[
 S_{(x,L')}\subseteq H_x=\sum_{L\ni x} S_{(x,L)}
 \subseteq K_{(x,L')}.
\]
The composites \(S\to\pi^*E/\pi^*H\) and \(\pi^*H\to\pi^*E/K\)
therefore vanish on every fibre. Since \(I\) is reduced, both
vanish identically, proving \eqref{sandwich}. The chosen degree
is interior, so \(S\ne0\) and \(K\ne\pi^*E\). Taking ranks in
\eqref{sandwich} now gives \(0<s\le w\le s+b<\rk E\).
\end{proof}

\subsection{Uniformity and induction on the rank}\label{sec:envelope}

The inclusions \eqref{sandwich} alone do not imply uniformity.
We now determine the splitting types of \(H\) and \(E/H\) on every line.

\begin{proposition}\label{prop:uniform-envelope}
Let \(H\subset E\) be the subbundle constructed in
Proposition~\ref{prop:subbundle} for the interior degree \(e-1\).
Write \(e_i,m_i\) for the degrees and multiplicities of the chosen
bundle \(E\), and put \(s=\rk S\), \(b=\rk(K/S)\), and \(w=\rk H\).
Then \(H\) and \(E/H\) are uniform. More precisely, on every line \(L\),
\[
\begin{aligned}
 H|_L &\simeq
 \bigoplus_{e_i>e-1}\OO_L(e_i)^{\oplus m_i}
 \ \oplus\ \OO_L(e-1)^{\oplus(w-s)},\\
 (E/H)|_L &\simeq
 \OO_L(e-1)^{\oplus(s+b-w)}
 \ \oplus\ \bigoplus_{e_i<e-1}\OO_L(e_i)^{\oplus m_i}.
\end{aligned}
\]
\end{proposition}
\begin{proof}
Write $S_L,K_L$ for the restrictions to $\rho^{-1}(L)\simeq L$.
Let $A_{\rm mid}$ be the rank-$b$ bundle on $G$ for the middle grade.
By \eqref{sandwich}, we have a rank-$d$ subbundle
\[
 F=(\pi^*H/S)\otimes\pi^*\OO(1-e)
 \ \subset\ (K/S)\otimes\pi^*\OO(1-e)=\rho^*A_{\rm mid},
 \qquad d=w-s .
\]
We will show that $F_L$ is a constant subbundle of $\OO_L^b$ on
every line. This is immediate for $d=0$.

Since $\pi^*H$ is constant along the fibres of $\pi$, contraction of
the relative second fundamental form of $S$ gives a morphism
\[
 \theta:T_{I/\PP^n}\otimes S\longrightarrow\pi^*H/S .
\]
Fix \(x\). Since \(\PP(H_x)=Y_x\), every vector in \(H_x\) lies in
\(S_{(x,L)}\) for some line \(L\) through \(x\). Thus the evaluation
map \((L,v)\mapsto v\) from the total space of \(S|_{X_x}\) to
\(H_x\) is surjective. Over \(\mathbb C\), its differential is surjective at a
general $(L,v)$ by generic smoothness. Put $z=(x,L)$. The vertical
tangent space maps onto $S_z$. Modulo $S_z$, differentiating a local
section with value $v$ gives exactly
\[
 T_LX_x\longrightarrow H_x/S_z,\qquad
 \xi\longmapsto\theta_z(\xi\otimes v).
\]
Thus $\theta_z$ is surjective at this point.

Restrict to this $\rho$-fibre and twist by $\OO_L(1-e)$.
Since $T_{I/\PP^n}|_L\simeq\OO_L(-1)^{\oplus(n-1)}$, we obtain
\[
 S_L(-e)^{\oplus(n-1)}\longrightarrow F_L\lhook\joinrel\longrightarrow
 \OO_L^b .
\]
Each summand of \(S_L\) has degree at least \(e\), so
\(S_L(-e)^{\oplus(n-1)}\) is globally generated. Since \(\theta_z\)
is surjective, we can choose \(d\) global sections of this bundle
whose images form a basis of \((F_L)_x\). Their images in \(\OO_L^b\)
are constant, hence independent everywhere. Thus \(F_L\) is trivial
and \(\deg F_L=0\).

For any line $L'$, we have
\[
 \deg F_{L'}=c_1(H)\cdot L'-\sum_{e_i\ge e}m_i e_i-d(e-1).
\]
This number is independent of $L'$, hence zero. Every summand of
$F_{L'}\subset\OO_{L'}^b$ has nonpositive degree, so all have degree
zero. The inclusion is a constant matrix and the quotient is trivial.

Consequently, on every line, the two exact sequences are
\[
 \begin{aligned}
 0&\longrightarrow S_L\longrightarrow H|_L
   \longrightarrow\OO_L(e-1)^d\longrightarrow0,\\
 0&\longrightarrow\OO_L(e-1)^{b-d}\longrightarrow(E/H)|_L
   \longrightarrow E|_L/K_L\longrightarrow0 .
 \end{aligned}
\]
The degrees in $S_L$ are at least $e$ and those in $E|_L/K_L$
are at most $e-2$. Both extensions split by the vanishing of
$H^1(\PP^1,\OO(j))$ for $j\ge-1$. This gives the asserted types.
\end{proof}

By Proposition~\ref{prop:uniform-envelope}, the only degree that can
occur in the splitting types of both \(H\) and \(E/H\) is \(e-1\),
and the two multiplicities at this degree sum to \(b\).
Thus, if \(E\) satisfies the multiplicity bound in Theorem~\ref{th:main},
so do \(H\) and \(E/H\).
Since \(e-1\) is an interior degree, their ranks lie strictly
between \(0\) and \(\rk E\).

\begin{proof}[Proof of Theorem~\ref{th:main}]
We argue by strong induction on the rank. The assertion is immediate
in rank one. If there is only one degree, a twist makes the bundle
trivial on every line, hence trivial by
\cite[Ch.~I, Th.~3.2.1]{oss}.
Two consecutive degrees reduce by twisting to Theorem~\ref{th:two}.
In all remaining cases, we construct an exact sequence
\[
 0\longrightarrow H\longrightarrow F\longrightarrow Q\longrightarrow0
\]
on \(\PP^n\), where \(F=E\) or \(E^\vee\) and \(Q:=F/H\). If two adjacent degrees
differ by at least two, take \(F=E\) and use the descended subbundle
above that gap. On every line, \(H\) contains exactly the grades
above the gap and \(Q\) exactly those below it. Both groups are nonempty.

If there is no gap, there are now at least three degrees. Take \(F=E\)
or \(E^\vee\) in the orientation supplied by the preceding construction.
Duality negates the degrees but preserves their multiplicities.
Recall the construction in Section~\ref{sec:linefiltration}. For the
chosen interior grade \(e-1\) of multiplicity \(b\), let \(S\) be the
filtration term strictly above it. For each \(x\in\PP^n\), take the span
\[
             H_x=\sum_{L\ni x}S_{(x,L)}\ \subset F_x .
\]
In the chosen orientation, the union of the \(\PP(S_{(x,L)})\) is
already the linear space \(\PP(H_x)\). These spans have constant
dimension \(w\) and form the subbundle \(H\) of \eqref{sandwich};
the quotient has fibre \(Q_x=F_x/H_x\).
Proposition~\ref{prop:uniform-envelope} shows
that on every line \(H\) contains all the higher grades and \(w-s\)
copies of this middle grade; \(Q\) contains all the lower grades and
\(b-(w-s)\) copies of the middle grade. Since \(0\le w-s\le b\),
neither multiplicity exceeds \(b\). Even if one of these two numbers
is zero, there is still a higher grade in \(H\) and a lower grade in \(Q\).

Thus, in either case, \(H\) and \(Q\) have constant splitting types on
all lines, each multiplicity is at most \(n-2\), and both ranks are
positive. Their ranks sum to \(\rk F=\rk E\), so both are strictly
smaller than \(\rk E\). The induction hypothesis on the same \(\PP^n\)
therefore gives \(H\simeq\bigoplus_i\OO(h_i)\) and
\(Q\simeq\bigoplus_j\OO(q_j)\).
It remains to split the sequence on \(\PP^n\), not just on each line.
Since \(Q\) is locally free, its extension by \(H\) has class in
\[
 \operatorname{Ext}^1_{\PP^n}(Q,H)
 =H^1(\PP^n,Q^\vee\otimes H)
 =\bigoplus_{i,j} H^1(\PP^n,\OO(h_i-q_j))=0,
\]
by the vanishing of intermediate cohomology of line bundles on
\(\PP^n\) (\(n\ge3\)). Hence \(F\simeq H\oplus Q\).
If \(F=E^\vee\), dualize to obtain a sum of line bundles for \(E\).
Restricting this sum to any line and using uniqueness of the splitting
type on \(\PP^1\) recovers exactly the prescribed degrees and multiplicities.
\end{proof}

\section*{Acknowledgements}
The authors would like to thank Prof. Francesco Malaspina for his helpful discussions during the preparation of this manuscript.

This paper grew primarily out of sustained mathematical discussions with an artificial intelligence (AI) system.
These discussions shaped the development of the proofs and the exposition of the results.
The authors take responsibility for the mathematical arguments and the text.

\end{document}